\documentclass[11pt]{amsart}
\usepackage[utf8]{inputenc}
\usepackage{amsmath,amsthm,amsfonts,amssymb,mathtools}
\usepackage[margin=1.1in]{geometry}
\usepackage{booktabs,array}
\usepackage{enumitem}
\usepackage{hyperref}

\title{Small height generators of ideals in number fields}
\author{Trung Nguyen}
\date{}

\numberwithin{equation}{section}

\newtheorem{theorem}{Theorem}[section]
\newtheorem{corollary}[theorem]{Corollary}
\newtheorem{lemma}[theorem]{Lemma}
\newtheorem{definition}[theorem]{Definition}

\newcommand{\ZZ}{\mathbb{Z}}
\newcommand{\RR}{\mathbb{R}}
\newcommand{\QQ}{\mathbb{Q}}
\newcommand{\CC}{\mathbb{C}}
\DeclareMathOperator{\Norm}{Norm}
\DeclareMathOperator{\Reg}{Reg}

\DeclareMathOperator{\Vol}{Vol}

\newcommand{\OO}{\mathcal{O}_k}
\newcommand{\nrm}[1]{\lVert #1\rVert}
\newcommand{\KR}{K_{\RR}}
\DeclareMathOperator{\Tr}{Tr}
\newtheorem{proposition}[theorem]{Proposition}
\theoremstyle{definition}

\newtheorem{rem}[theorem]{Remark}
\begin{document}

\begin{abstract}
Let $k$ be a number field. It is a well-known fact that any ideal $I$ in the ring of integers $\mathcal{O}_k$ can be generated by at most two elements. The proof of this fact involves the Chinese remainder theorem. In this paper, we prove a quantitative version of the Chinese remainder theorem and use it to find generators of ideals of small height. We also find generators of small height for principal ideals. The proofs use ideas from the geometry of numbers. Lastly, we count the generators of bounded height for an ideal.
\end{abstract}
\maketitle

\bigskip
\section{Introduction}
Let $k$ be a number field of degree $d=[k:\mathbb Q]$ with ring of integers $\mathcal O_k$
and discriminant $D_k$. Let $H:k^{*}\rightarrow [1,\infty)$ be the absolute Weil height, defined in \eqref{wh}, and let $h:k^{*}\rightarrow [0,\infty)$ be the logarithmic height, defined in \eqref{lh}.  Since the work of Northcott, small-height generators of algebraic objects have been
studied in many settings. For the field itself, the primitive element theorem gives a generator of $k$ as a field extension of $\mathbb{Q}$, and one may ask for such an element of small height. Ruppert~\cite{rup} asked whether there
is a constant $A=A(d)$ such that every number field $k$ of degree $d$ contains a
primitive element $\alpha$, i.e.\ $k=\mathbb Q(\alpha)$, with
\[
H(\alpha)\le A\,|D_k|^{1/(2d)}.
\]
Vaaler and Widmer~\cite{vaaler} answered this affirmatively for fields with a real
embedding, and Akhtari, Vaaler and Widmer~\cite{akhtari2} obtained a partial answer for
totally complex fields. This question has now been answered affirmatively for all fields by Bhargava and Vemulapalli \cite{bhar}. If $k$ is, moreover, Galois over $\mathbb{Q}$, the normal basis theorem gives a normal basis $\sigma_1(\alpha),\dots,\sigma_d(\alpha),$ and one can ask for such an $\alpha$ of small height. This question was considered in \cite{fukshansky3} and \cite{Aut}.

It is natural to ask for small generators of other algebraic
structures attached to $k$, and in particular of an ideal $I\subseteq\mathcal O_k$. There are two ways to view $I$. First, we can view $I$ as a $\mathbb Z$-module and ask for a $\mathbb Z$-basis of small height. This direction was considered by Fukshansky and
Wang~\cite{fukshansky2}, both for arbitrary $\mathbb{Z}$-bases and for $\mathbb{Z}$-bases all of whose elements are totally positive. Second, we can view $I$ as an $\mathcal O_k$-module and ask for generators of small height. This paper pursues this second direction. It is classical~\cite{marcus} that every
ideal of $\mathcal O_k$ is generated by two elements, and the proof uses the Chinese
remainder theorem.  We prove a quantitative form of that theorem and use it to show that
the two generators can be chosen with heights bounded by a constant multiple of $N(I)^{1/d}$, where the constant depends
only on the field.

The manuscript is organized as follows. In Section~\ref{sec:principal}, we consider the case of principal ideals. We will use the notion of the inhomogeneous minimum of a lattice, introduced in Section~\ref{sec:inhom}. Combining work of Akhtari and Vaaler~\cite{akhtari3} with Voutier's lower bound for the height~\cite{Vou}, we deduce the following bound for generators of principal ideals.
\begin{theorem}\label{thm1.1}
Let $k$ be a number field of degree $d\ge 2.$ Let $r\ge 1$ be the rank of the unit group $\mathcal{O}^{\times}_k$ and $\Reg(k)$ the regulator of $k$. Assume $I$ is a nonzero principal ideal in $\mathcal{O}_k$. Then there exists a generator $\alpha \in \mathcal{O}_k$ for $I$ such that
\begin{equation}
H(\alpha) \le  e^{C_1}N(I)^{1/d}.
\end{equation}
 Here $C_1$ depends only on $k$; an explicit formula for $C_1$ is given in \eqref{eq:C1}.
\end{theorem}

Theorem \ref{thm1.1} is a simplified version of the more precise Theorem \ref{thm:principal}. Theorem \ref{thm:principal} proves that if $N(I)$ is large enough, we can choose a generator $\alpha$ with height $N(I)^{1/d}$, the smallest height possible for an element in $I$. We show in Proposition \ref{prop:realquad} that the bound \eqref{eq:prin} of Theorem \ref{thm:principal} is sharp: equality holds for the prime ideal $\mathfrak p$ above $2$ in $k=\QQ(\sqrt p)$, where $p\equiv3\pmod 4$ is a prime. Bounds of this shape are classical in the theory of unit equations; see Bugeaud and Gy\H{o}ry~\cite[Lemma~2]{BG}. Akhtari and Vaaler~\cite[Theorem~1.1]{AV18} proved that every principal ideal $I$ of $\OO$ has a generator $\alpha$ with $h(\alpha)\le\frac1d\log N(I)+\frac12\sum_{j=1}^r h(\varepsilon_j)$, where $\varepsilon_1,\dots,\varepsilon_r$ are any multiplicatively independent units of $\OO$. Theorem~\ref{thm:principal} expresses the bound through the inhomogeneous minimum $\rho$ of the unit lattice, which is the correct quantity by Proposition~\ref{prop:lower}, and it implies the bound of~\cite{AV18} (Remark~\ref{rem:AV}).

For nonprincipal ideals, we prove the following.
 \begin{theorem}\label{boundgen}
Let $k$ be a number field of degree $d$. Assume $k$ has discriminant $D_k$ and $r_2$ pairs of complex conjugate embeddings. Let $I$ be a nonprincipal ideal of $\mathcal{O}_k.$ There exist $\alpha,\beta\in I$ such that $$I=(\alpha,\beta),$$
\begin{equation} \label{alpha2}
H(\alpha)\leq \left(\dfrac{2}{\pi}\right)^{r_2/d}|D_k|^{1/(2d)}N(I)^{1/d},
\end{equation}
\begin{equation}\label{beta2}
   H(\beta)\leq \frac{\sqrt{d}}{2}\left(\dfrac{2}{\pi}\right)^{r_2/d}|D_k|^{3/(2d)}N(I)^{1/d},
\end{equation}
and
\begin{equation}\label{alphabeta}
   H(\alpha, \beta)\leq \frac{\sqrt{d}}{2}\left(\dfrac{2}{\pi}\right)^{r_2/d}|D_k|^{3/(2d)}N(I)^{1/d}.
\end{equation}
\end{theorem}

 The proof of this theorem uses the Chinese remainder theorem. The proof in~\cite{marcus} that any ideal in $\mathcal{O}_k$ can be generated by at most two elements applies the Chinese remainder theorem to choose a second generator, given a nonzero first element of the ideal. We prove the following quantitative version of the Chinese remainder theorem.

\begin{theorem} \label{thm:name}
Let $k$ be a number field of degree $d$ over $\mathbb{Q}$ with discriminant $D_k$. Let $I_1,I_2,\dots,I_n$ be pairwise relatively prime nonzero ideals of $\mathcal{O}_k$, let $\alpha_1,\alpha_2,\dots,\alpha_n$ be elements of $\mathcal{O}_k$, and put
$$I=\prod_{i=1}^{n}I_i.$$
Suppose $0$ does not satisfy the following system of congruences:
\begin{equation} \label{eq:system1}
\begin{cases}
    x \equiv \alpha_1 \pmod{I_1} \\
    x \equiv \alpha_2 \pmod{I_2} \\
     \quad \vdots \\
    x \equiv \alpha_n \pmod{I_n}
\end{cases}
\end{equation}
Then there exists a nonzero element $\alpha \in \mathcal{O}_k$ satisfying the system \eqref{eq:system1} such that
\begin{equation}\label{eq:abs}
|\alpha|_v\leq \frac{\sqrt d}{2}\,\big(|D_k|\,N(I)\big)^{1/d}
\end{equation}
for all infinite places $v$ of $k$. Consequently,
\begin{equation}\label{eq:heightcrt}
H(\alpha)\leq \frac{\sqrt d}{2}\,\big(|D_k|\,N(I)\big)^{1/d}.
\end{equation}
\end{theorem}

The proof uses the inhomogeneous minimum of a lattice 
introduced in Section~\ref{sec:inhom}. The inhomogeneous minimum is then bounded using Banaszczyk's transference theorem \cite[Theorem~2.2]{Ban}, applied to the lattice coming from $I_1\cdots I_n$ and its dual. Banaszczyk's theorem was used in a similar way by Bayer-Fluckiger~\cite{BF06} to bound Euclidean minima of number fields. Bounds of the form $\lambda_d(I)\ll_d|D_k|^{1/d}N(I)^{1/d}$ for the last successive minimum of the lattice of $I$ are known (\cite[Theorem~3.1]{BSTTTZ} for $I=\OO$, and \cite{FHM} in general), and together with \eqref{jarnik} they give a bound of the shape of Theorem~\ref{thm:name} with an unspecified constant depending on $d$.

Inspired by \cite[Theorem~1.3]{fukshansky2}, when $k$ is totally real, we prove that any nonzero ideal $I$ can be generated by two totally positive elements of small height:
\begin{theorem}\label{boundgenpos}
Let $k$ be a totally real number field of degree $d$ and discriminant $D_k$. Let $I$ be a nonzero ideal of $\mathcal{O}_k.$ There exist totally positive $\alpha,\beta\in I$ such that $$I=(\alpha,\beta),$$
\begin{equation}\label{alpha821}
H(\alpha)\leq 2\sqrt{d} |D_k|^{1/d}N(I)^{1/d},   \end{equation}

\begin{equation}\label{beta821}
   H(\beta)\leq 4d|D_k|^{2/d}N(I)^{1/d},
\end{equation}
and
    \begin{equation}\label{alphabeta821}
   H(\alpha,\beta)\leq 4d|D_k|^{2/d}N(I)^{1/d}.
\end{equation}
\end{theorem}
We remark that for any nonzero $\alpha\in I$, since $|\alpha|_v\le 1$ at every finite place $v$, we have
$$H^d(\alpha)=\prod_{v|\infty}\max(1, |\alpha|_v^{d_v})\geq \prod_{v|\infty} |\alpha|_v^{d_v}=|\mathrm{Norm}_{k/\mathbb{Q}}(\alpha)|\geq N(I),$$
so that
$$H(\alpha)\geq N(I)^{1/d}.$$
Thus, the bounds in Theorems~\ref{thm1.1}, \ref{boundgen}, and~\ref{boundgenpos} have the optimal order of magnitude $N(I)^{1/d},$ up to a multiplicative constant that depends only on the number field.

Lastly, using the work of Widmer \cite{Wid,widmer}, we count the  generators of bounded height for an ideal: for principal ideals in Section~\ref{countprin}, and for $n$-tuples generating an ideal in Section~\ref{countntuple}.

\begin{theorem}\label{prop:count}
Let $k$ be a number field of degree $d$ with unit rank $r\ge1$, regulator $\Reg(k)$, and $w_k$ roots of unity. Let $I$ be a nonzero principal ideal of $\OO$, and for $X\ge1$ let
\[
\mathcal N_I(X)=\#\{\alpha\in\OO:\ (\alpha)=I,\ H(\alpha)\le X\}
\]
be the number of generators of $I$ of height at most $X$. Then, as $X\to\infty$,
\begin{equation}\label{eq:countintro}
\mathcal N_I(X)=\frac{w_k\,(2r)!}{(r!)^3\,\Reg(k)}\,\big(d\log X\big)^r+O_{k,N(I)}\big((\log X)^{r-1}\big).
\end{equation}
\end{theorem}
The main term does not depend on $I$, and the error term is explicit: see \eqref{errorunit} for $r\ge2$, and Proposition~\ref{prop:r1}, which gives $\big|\mathcal N_I(X)-\frac{2w_kd\log X}{\Reg(k)}\big|\le w_k\big(1+\frac{\log N(I)}{\Reg(k)}\big)$ for $r=1$ and $X\ge N(I)^{1/d}$.
\begin{theorem}\label{thm:tupleintro}
Let $k$ be a number field of degree $d\ge2$ with discriminant $D_k$, $r_1$ real places and $r_2$ complex places, let $I$ be a nonzero ideal of $\OO$, and let $n\ge2$. Let $N^*(I,n,X)$ be the number of $n$-tuples $(\alpha_1,\dots,\alpha_n)\in I^n$ that generate $I$ and satisfy $H(\alpha_1,\dots,\alpha_n)\le X$. Then, as $X\to\infty$,
\[
N^*(I,n,X)=\frac{2^{n(r_1+r_2)}\pi^{nr_2}}{|D_k|^{n/2}N(I)^n\,\zeta_k(n)}\,X^{nd}P(\log X^{nd})+O_{k,n,N(I)}\big(X^{nd-1}(\log X)^{r_1+r_2-1}\big),
\]
where $\zeta_k$ is the Dedekind zeta function of $k$ and $P(x)=\sum_{i=0}^{r_1+r_2-1}\frac1{i!}\binom{r_1+r_2-1}{i}x^i$.
\end{theorem}
An explicit error term is given in Theorem~\ref{lem:countgen_explicit}.

\section{Notation}
Throughout this paper, we fix a number field $k$ of degree $d\geq 2$ over $\mathbb{Q}.$
Assume $k$ has ring of integers $\mathcal{O}_k,$ discriminant $D_k,$ regulator $\mathrm{Reg}(k),$ $r_2$ pairs of complex conjugate embeddings, and the rank of its unit group $\mathcal{O}^{\times}_k$ is $r.$ For any nonzero ideal $I$ of $\mathcal{O}_k$, define its norm by $N(I)=[\mathcal{O}_k:I].$
 
Let $v$ denote a place of $k$, and denote by $k_v$  the completion of $k$ at the place $v$. If
the restriction of an absolute value from the place $v$ to the subfield $\mathbb{Q}$ is equivalent to
$|\cdot|_{\infty}$, then $v$ is an archimedean place. In this case, the completion $k_v$
is isomorphic to either $\mathbb{R}$ or $\mathbb{C}$, and so the local degree $d_v=[k_v : \mathbb{Q}_{\infty}]$ is either $1$ or $2,$ depending on whether the place $v$ is a real or a complex place.
If the
restriction of an absolute value from the place $v$ to the subfield $\mathbb{Q}$ is equivalent to $|\cdot|_p$
for some prime number $p$, then $v$ is a non-archimedean place. In this
case the local degree $d_v=[k_v : \mathbb{Q}_p]$ is finite. The local degrees and the global degree
$d=[k : \mathbb{Q}]$ are related by the basic equation
\begin{equation}\label{sumlocdeg}
    d=\sum_{v|u}d_v
\end{equation}
for any place $u$ of $\mathbb{Q}$.
 
For each place $v$ of $k$, we choose an absolute value $|\cdot|_v$ as follows:
 
If $v|\infty$ then $|\cdot|_v$ is the unique absolute value of $k_v$ extending the usual absolute value on $\mathbb{Q}$.
 
If $v|p$ then  $|\cdot|_v$ is the unique absolute value of $k_v$ extending the $p$-adic absolute value on $\mathbb{Q}_p$.

We recall the product formula: for all nonzero $x\in k$, $|x|_v=1$ for all but finitely many places $v$, and
$$\prod_{v}|x|^{d_v}_v=1. $$
 
We define the absolute affine Weil height of $(\alpha_1,\dots,\alpha_n)\in k^n$ as
\begin{equation}\label{wh}
    H(\alpha_1,\dots,\alpha_n)=\prod_{v} \max(1,|\alpha_1|_v,\dots,|\alpha_n|_v)^{d_v/d}.
\end{equation}
 
The product in \eqref{wh} is a finite product since $|x|_v=1$ for all but finitely many places $v.$ We will also make use of the log height
\begin{equation}\label{lh}
    h(\alpha)=\log H(\alpha).
\end{equation}
We also write $\log^{+}x=\max(\log x,0),$ and so

\begin{equation}\label{lh+}
    h(\alpha)=\sum_{v} \frac{d_v}{d}\log^{+}|\alpha|_v.
\end{equation}
For any $\alpha, \beta \in\overline{\mathbb{Q}}$, the logarithmic height satisfies
 
$$h(\alpha\beta)\leq h(\alpha)+h(\beta),$$
 
$$h(\alpha)=h(\alpha^{-1})\quad\text{if } \alpha\neq 0.$$
 
Proofs of these properties can be found in \cite[Chapter~3]{zan}.
\section{The inhomogeneous minimum of a lattice}\label{sec:inhom}
 In this section, we introduce the notion of the inhomogeneous minimum of a lattice that we will use throughout the paper. For more information about the inhomogeneous minimum, see \cite [Chapter~XI, \S1]{Cas}. Let $V$ be a real vector space of dimension $n\ge1$ and $L\subset V$  a lattice of rank $n$, that is, a discrete subgroup of $V$ that spans $V$. We fix a Haar measure $\Vol$ on $V$ and denote by $\det L$  the volume of a fundamental parallelotope of $L$. (For $V=\RR^n$ with Lebesgue measure, $\det L=|\det(b_1,\dots,b_n)|$ for any basis $b_1,\dots,b_n$ of $L$.) 
 We follow \cite[Chapter~IV, \S1]{Cas} for the definition of a distance function on $V$.
\begin{definition}\label{def:dist}
A \emph{distance function} on $V$ is a continuous function $F:V\to[0,\infty)$ such that $F(tx)=tF(x)$ for all $x\in V$ and $t\ge0$, and $F(x)>0$ for $x\ne0$. It is \emph{symmetric} if $F(-x)=F(x)$ for all $x$, and \emph{convex} if $F(x+y)\le F(x)+F(y)$ for all $x,y$. Its \emph{unit body} is $K_F=\{x\in V:F(x)\le1\}$.
\end{definition}
  Our main examples of distance functions are the sup norm $\|x\|_{\infty}=\max_i|x_i|$, the $\ell_1$-norm $\|x\|_1=\sum_i|x_i|$ and the $\ell_2$-norm   $\|x\|_2=(\sum_ix_i^2)^{1/2}$ on $\RR^n$, and their restrictions to linear subspaces of $\RR^n$.
 
Fix any Euclidean norm $|\cdot|$ on $V$. Since $F$ is continuous and positive on the compact set $\{|x|=1\}$, there are constants $0<a\le b$ with
\begin{equation}\label{eq:equiv}
a|x|\le F(x)\le b|x|\qquad(x\in V).
\end{equation}
In particular $K_F$ is compact, and for a fixed  $z\in V,$ and $T\ge0,$  the set $\{u\in L:F(z-u)\le T\}$   is a finite set, since it consists of lattice points in a bounded region.
 
\begin{definition}\label{def:inhom}
For $z\in V$ put
\[
m(F,L;z)=\min_{u\in L}F(z-u),
\]
the minimum being attained by the finiteness observed above. The \emph{inhomogeneous minimum} of the lattice $L$ with respect to the distance function $F$ is
\[
\mu(F,L)=\sup_{z\in V}m(F,L;z).
\]
For $1\le i\le n,$ the \emph{successive minima} $\lambda_i=\lambda_i(F,L)$ of the lattice $L$ with respect to the distance function $F$ are defined as
\[
\lambda_i(F,L)=\min\big\{\lambda\ge0:\ L\cap\{F\le\lambda\}\text{ contains }i\text{ linearly independent vectors}\big\}.
\]
\end{definition}
 
The minimum in the definition of $\lambda_i$ exists because only finitely many lattice points lie in any set $\{F\le\lambda\}$. Clearly $0<\lambda_1(F,L)\le\dots\le\lambda_n(F,L)$, and there are linearly independent vectors $v_1,\dots,v_n\in L$ with $F(v_i)=\lambda_i(F,L)$ for every $i$  (see \cite[Chapter~VIII, \S1]{Cas}). If $F$ is symmetric
and convex, then the  following inequalities relate the inhomogeneous minimum $\mu(F,L)$ to the successive minima $\lambda_i$:
\begin{equation}\label{jarnik}
    \tfrac12\lambda_n\ \le\ \mu(F,L)\ \le\ \tfrac12(\lambda_1+\dots+\lambda_n)\ \le\ \tfrac n2\lambda_n .
\end{equation} A proof can be found in \cite [Chapter~XI, \S3]{Cas}.

\begin{lemma}\label{lem:basic}
 Let $V$ be a real vector space of dimension $n$ with a distance function $F$ and  unit body $K_F$, and let $L\subset V$ be a lattice of rank $n$. Then the function $z\mapsto m(F,L;z)$ is $L$-periodic, and the supremum defining $\mu(F,L)$ is attained. 
\end{lemma}
\begin{proof}
 Periodicity is clear from the definition of $m(F,L;z)$. The proof that the supremum defining $\mu(F,L)$ is attained can be found in \cite[Chapter~XI, \S1]{Cas}.
\end{proof}
Lemma \ref{lem:basic} implies that we can use the following alternative definition for the inhomogeneous minimum of the lattice $L$ with respect to the distance function $F$: 
\[
\mu(F,L)=\max_{z\in V}\min_{u\in L}F(z-u).
\] We recall Minkowski's second theorem \cite[Chapter~VIII, Theorem~V]{Cas}, which for a symmetric convex distance function implies that
\begin{equation}\label{eq:mink2}
\frac{2^n}{n!}\det L\ \le\ \lambda_1\cdots\lambda_n\Vol(K_F)\ \le\ 2^n\det L.
\end{equation}

\section{Generators for principal ideals }\label{sec:principal}
Throughout this section, let $k$ be a number field of degree $d,$ with ring of integers $\OO,$ rank of the unit group $r,$ and regulator $\Reg(k)$. In this section, we will prove the existence of a generator for a principal ideal $I\subset \OO$ with small height. Assume  $k$ has infinite places $v_0,\dots,v_r, r\geq 1.$  We can embed $\alpha\in k^{\times}$ into $\RR^{r+1}$ by the logarithmic embedding: 
    \begin{equation}\label{logembed}
    \ell(\alpha)=\big(d_v\log|\alpha|_v\big)_{v\mid\infty}\in\RR^{r+1}.
    \end{equation}

The coordinates of $\ell(\alpha)$ sum to $\log|\Norm_{k/\QQ}(\alpha)|$. Let \begin{equation}\label{hyperspace}
    \mathcal H=\{z\in\RR^{r+1}:\sum_vz_v=0\}.
\end{equation}
 By Dirichlet's unit theorem \cite[Chapter 5, Theorem 38]{marcus}, $\Lambda=\ell(\OO^\times)$ is a lattice of rank $r$ in $\mathcal H$. We write $\nrm\cdot_1$ for the $\ell^1$-norm, $K=\{z\in\mathcal H:\nrm z_1\le1\}$ for its unit ball in $\mathcal H$, and
\begin{equation}\label{rho}
    \rho=\mu(\nrm\cdot_1,\Lambda)=\max_{z\in\mathcal H}\ \min_{u\in\Lambda}\nrm{z-u}_1
\end{equation}
for the inhomogeneous minimum of $\Lambda$ with respect to the distance function $\nrm\cdot_1$. 
Let $\pi:\RR^{r+1}\to\RR^r$ be the projection $\pi(z)=(z_v)_{v\neq v_0}$; its restriction to $\mathcal H$ is a linear isomorphism, and it maps $\ell(\varepsilon)$ to $\big(d_v\log|\varepsilon|_v\big)_{v\neq v_0}$ for $\varepsilon\in\OO^\times$. Then $\Gamma=\pi(\Lambda)$ is a lattice in $\RR^r$ with determinant $\Reg(k)$, by the definition of the regulator of a number field \cite[Chapter I, \S7]{neukirch}, and we use on $\mathcal H$ the measure $\Vol$ transported from Lebesgue measure on $\RR^r$ by $\pi$, so that $\det\Lambda=\Reg(k)$.  
 By \cite[Lemma 4.1]{akhtari3}, 
\begin{equation}\label{volk}
    \mathrm{Vol}_r\big(\pi(K)\big)=\frac{(2r)!}{2^r\,(r!)^3}.
\end{equation}
Finally, let
\begin{equation}\label{minh}
    \eta_k=\min\{h(\varepsilon):\ \varepsilon\in\OO^\times\text{ not a root of unity}\}>0.
\end{equation}

\begin{lemma}\label{lemma1}
    With notation as above, let $\lambda_1\le\dots\le\lambda_r$ be the successive minima of $\Lambda$ with respect to the distance function $\nrm\cdot_1$.  Then
\[
\lambda_1\cdots\lambda_r\le\frac{4^r(r!)^3}{(2r)!}\,\Reg(k).
\]

\end{lemma}
\begin{proof}
    This inequality follows from  \eqref{eq:mink2} applied to the lattice $\Gamma=\pi(\Lambda)$ with determinant $\Reg(k)$  and  \eqref{volk}. 
\end{proof}

We need the following  height identity.
\begin{lemma}\label{lem:id}
With notation as above,
 for every nonzero $\alpha\in\OO$,
\[
h(\alpha)=\frac{\log|\Norm_{k/\QQ}(\alpha)|+\nrm{\ell(\alpha)}_1}{2d}.
\]
In particular $\nrm{\ell(\varepsilon)}_1=2d\,h(\varepsilon)$ for every unit $\varepsilon\in \OO^{\times}$, and $\lambda_1=2d\,\eta_k$.
\end{lemma}
 
\begin{proof}
 Since $\alpha$ is integral, $|\alpha|_v\leq1$ for all finite places $v$ of $k$. Thus, $$h(\alpha)=\frac1d\sum_{v\mid\infty}d_v\log^+|\alpha|_v.$$ 
 Note that  $\max(x, 0) = \frac{1}{2}(|x| + x)$,  hence
 \begin{align*}
d \, h(\alpha) &= \sum_{v|\infty} d_v \log^+ |\alpha|_v \\
&= \frac{1}{2} \sum_{v|\infty} d_v \left( |\log |\alpha|_v| + \log |\alpha|_v \right) \\
&= \frac{1}{2} \sum_{v|\infty} d_v \log |\alpha|_v + \frac{1}{2} \sum_{v|\infty} d_v |\log |\alpha|_v| \\
&= \frac{\log |\mathrm{Norm}_{k/\mathbb{Q}}(\alpha)| + ||\ell(\alpha)||_1}{2}
\end{align*}
Thus, if $\varepsilon$ is a unit in $\OO^{\times}$, then $|\Norm_{k/\QQ}(\varepsilon)|=1$ and $2dh(\varepsilon)=\nrm{\ell(\varepsilon)}_1$. Since the kernel of $\ell$ on $\OO^\times$ consists of the roots of unity, $\lambda_1=\min\nrm{\ell(\varepsilon)}_1=2d\,\eta_k$, the minimum being over units $\varepsilon$ that are not roots of unity.
\end{proof}
 If $k$ has unit rank $r=0$, which (as $d\ge2$) happens only when  $k$ is an imaginary quadratic field, then any two generators of a principal ideal $I$ differ by a root of unity, so every generator $\alpha$ of $I$ satisfies $H(\alpha)=N(I)^{1/d}$. The case $r\ge1$ is treated in the next theorem.
\begin{theorem}\label{thm:principal}
Let $k$ be a number field of degree $d$, with rank of unit group $r\ge 1$. Let $I$ be a nonzero principal ideal of $\OO$. Then $I$ has a generator $\alpha$ with
\begin{equation}\label{eq:prin}
h(\alpha)\le\max\Big\{\frac{\log N(I)}d,\ \ \frac r{r+1}\cdot\frac{\log N(I)}d+\frac\rho{2d}\Big\},
\end{equation}
where $\rho$ is the inhomogeneous minimum for the unit lattice $\Lambda$, defined in \eqref{rho}.
Moreover, for every real number $\eta$ with $0<\eta\le\eta_k=\min\{h(\varepsilon):\ \varepsilon\in\OO^\times\text{ not a root of unity}\}$,
\begin{equation}\label{eq:eta}
\frac\rho{2d}\ \le\ \frac{r-1}2\,\eta+\frac{2^{r-1}(r!)^3}{(2r)!}\frac{\Reg(k)}{d^{\,r}\,\eta^{\,r-1}},
\end{equation}
and in particular
\begin{equation}\label{eq:C1}
\frac\rho{2d}\ \le\ \frac{C_1}r+\frac{r-1}{d\,(\log3d)^3}\ \le\ C_1,\qquad\text{where}\quad C_1:=\frac{r\,(r!)^3}{(2r)!\;d}\,(\log3d)^{3(r-1)}\,\Reg(k).
\end{equation}
Consequently, $I$ has a generator $\alpha$ such that
\begin{equation}\label{principalgenerator}
    H(\alpha)\le\max\big\{N(I)^{1/d},\ e^{C_1}N(I)^{r/((r+1)d)}\big\}\le e^{C_1}N(I)^{1/d},
\end{equation}
and if $N(I)\ge e^{(r+1)dC_1}$, then $I$ has a generator $\alpha$ with $H(\alpha)=N(I)^{1/d}$. 
\end{theorem}
 
\begin{proof}
Since $I$ is principal, we can write $I=(\gamma)$ for some $\gamma\in \OO$. Then $$\log N(I)=\log|\Norm_{k/\QQ}(\gamma)|\ge0,$$ and we let $$c=\big(\dfrac{\log N(I)}{r+1},\dots,\dfrac{\log N(I)}{r+1}\big)\in\RR^{r+1}.$$ Since the coordinates of $\ell(\gamma)$ sum to $\log|\Norm_{k/\QQ}(\gamma)|=\log N(I)$,  we get that $\ell(\gamma)-c\in\mathcal H$. From the definition \eqref{rho} of the inhomogeneous minimum $\rho$, there is a unit $u\in \OO^{\times}$ such that $\nrm{\ell(\gamma)+\ell(u)-c}_1\le\rho$. Let $\alpha=u\gamma$ and $w=\ell(\alpha)-c$; then $w\in\mathcal H$ and $\nrm w_1\le\rho$. Because the coordinates of $w$ sum to zero, its negative coordinates sum to $-\frac12\nrm w_1$. Thus, 
\begin{align*}
\|\ell(\alpha)\|_1 &= \sum_v \left| \frac{\log N(I)}{r+1} + w_v \right| \\
&= \sum_v \left( \frac{\log N(I)}{r+1} + w_v \right) + 2 \sum_v \max\left\{0, -w_v - \frac{\log N(I)}{r+1}\right\} \\
&= \log N(I) + 2 \sum_v \max\left\{0, -w_v - \frac{\log N(I)}{r+1}\right\}.
\end{align*}
If the last sum is not zero, then at least one of its terms is positive, and then the sum is at most $$\sum_{w_v<0}(-w_v)-\log N(I)/(r+1)=\frac12\nrm w_1-\log N(I)/(r+1).$$ Hence $$\nrm{\ell(\alpha)}_1\le\log N(I)+\max\{0,\rho-2\log N(I)/(r+1)\},$$ and Lemma~\ref{lem:id} gives
\[
h(\alpha)\le\frac{\log N(I)}d+\max\Big\{0,\ \frac\rho{2d}-\frac{\log N(I)}{(r+1)d}\Big\},
\]
which is \eqref{eq:prin}.

Let $\lambda_1\le\dots\le\lambda_r$ be the successive minima of $\Lambda$ with respect to the distance function $\nrm\cdot_1$. To prove \eqref{eq:eta}, let $m=2d\eta\leq 2d\eta_k=\lambda_1$. For real numbers $a,b\ge m$, we have $a+b\le m+ab/m$, because $(a-m)(b/m-1)\ge0$. By induction on $n$ this gives
\[
\lambda_1+\dots+\lambda_n\le(n-1)m+\frac{\lambda_1\cdots\lambda_n}{m^{n-1}}\qquad(1\le n\le r),
\]
 as we can take $a=\lambda_1\cdots\lambda_n/m^{n-1}\ge m$ and $b=\lambda_{n+1}\ge m$ for the inductive step. Applying \eqref{jarnik}, we get
\begin{equation}\label{rhoineq}
    \rho\le\frac12\sum_{j=1}^r\lambda_j\le\frac12\Big((r-1)m+\frac {\lambda_1\cdots\lambda_r}{m^{r-1}}\Big).
\end{equation}
By Lemma~\ref{lemma1}, \begin{equation}\label{boundproduct}
    \lambda_1\cdots\lambda_r\le \frac{4^r(r!)^3}{(2r)!}\Reg(k).
\end{equation}
Substituting \eqref{boundproduct} and $m=2d\eta$ into \eqref{rhoineq}, and dividing by $2d$, we get \eqref{eq:eta}. 
 
For \eqref{eq:C1}, let $\varepsilon\in \OO^{\times}$ be a unit that is not a root of unity, and let $D$ be its degree; then $2\le D\le d$, since $\pm1$ are roots of unity.    Voutier's theorem \cite[Corollary~2]{Vou} implies that  $$h(\varepsilon)>2/(D(\log3D)^3)\ge2/(d(\log3d)^3),$$  and thus 
\begin{equation}\label{etak}
    \eta_k\geq 2/(d(\log3d)^3).
\end{equation}
 By \eqref{etak}, $\eta=2/(d(\log3d)^3)$ is admissible in \eqref{eq:eta}; substituting it, we get the first inequality of \eqref{eq:C1}. For the second one, \eqref{boundproduct} and Lemma \ref{lem:id}  imply that
 \begin{equation}\label{regk}
     \Reg(k)\geq \lambda^{r}_1\frac{(2r)!}{4^r(r!)^3}=(2d\eta_k)^r\frac{(2r)!}{4^r(r!)^3}.
 \end{equation}
 Substituting \eqref{etak} into \eqref{regk}, we get $$\Reg(k)\ge \frac{(2r)!}{(r!)^3}\frac{1}{(\log3d)^{3r}}.$$ This is equivalent to $C_1\geq  \dfrac{r}{d(\log3d)^{3}},$ which implies the second inequality of \eqref{eq:C1}. Finally, \eqref{principalgenerator} follows from \eqref{eq:prin}, \eqref{eq:C1} and the fact that $N(I)\ge1$. The last claim of the theorem holds, since $\max\big\{N(I)^{1/d},\ e^{C_1}N(I)^{r/((r+1)d)}\big\}=N(I)^{1/d}$ if $N(I)\ge e^{(r+1)dC_1}$, while every generator $\alpha$ of $I$ satisfies $H(\alpha)\ge N(I)^{1/d}.$  
\end{proof}

\begin{rem}\label{rem:AV}
Let $\varepsilon_1,\dots,\varepsilon_r$ be multiplicatively independent units of $\OO$. Then
\begin{equation}\label{eq:rhoAV}
\rho\le d\sum_{j=1}^r h(\varepsilon_j).
\end{equation}
Indeed, the kernel of $\ell$ on $\OO^\times$ consists of the roots of unity, so the vectors $w_j=\ell(\varepsilon_j)\in\Lambda$ are linearly independent over $\ZZ$, hence over $\RR$ because $\Lambda$ is a lattice. Every $z\in\mathcal H$ can therefore be written as $z=\sum_jt_jw_j$ with $t_j\in\RR$. If $n_j$ is an integer nearest to $t_j$, then by Lemma~\ref{lem:id}
\[
\Big\|z-\sum_jn_jw_j\Big\|_1\le\frac12\sum_j\nrm{w_j}_1=d\sum_jh(\varepsilon_j).
\]
By \eqref{eq:prin} and \eqref{eq:rhoAV}, every principal ideal $I$ has a generator $\alpha$ with
\[
h(\alpha)\le\frac{\log N(I)}d+\frac\rho{2d}\le\frac{\log N(I)}d+\frac12\sum_{j=1}^rh(\varepsilon_j),
\]
which is the bound of Akhtari and Vaaler~\cite[Theorem~1.1]{AV18} in the case of the ring of integers. 
\end{rem}

There are lower bounds for $\eta_k$ for some special fields that do not depend on the degree. In those cases, \eqref{eq:eta} can give a sharper height bound than \eqref{principalgenerator}.
 
\begin{corollary}\label{cor:special}
Let $c_S=\frac12\log\frac{1+\sqrt5}2$ and $c_A=\frac1{12}\log5$. Suppose that $k$ has unit rank $r\ge1$ and is totally real, a CM field, or abelian over $\QQ$, and put $c=c_S$ in the first two cases and $c=c_A$ in the third. Let
\[
B_k=\frac{r-1}2\,c+\frac{2^{r-1}(r!)^3}{(2r)!}\cdot\frac{\Reg(k)}{d^{\,r}c^{\,r-1}}.
\]
Then every principal ideal $I$ of $\OO$ has a generator $\alpha$ with
\begin{equation}\label{eq:special}
h(\alpha)\le\max\Big\{\frac{\log N(I)}d,\ \ \frac r{r+1}\cdot\frac{\log N(I)}d+B_k\Big\}\le\frac{\log N(I)}d+B_k.
\end{equation}
Moreover, if $N(I)\ge e^{(r+1)dB_k}$, then $I$ has a generator $\alpha$ with  $H(\alpha)=N(I)^{1/d}$.
\end{corollary}

\begin{proof}
It suffices to show that $\eta_k\ge c$, as then \eqref{eq:special} would follow from \eqref{eq:prin} and \eqref{eq:eta} with $\eta=c$. 
If $k$ is totally real or CM,  \cite[Corollary~$1'$]{Sch} shows  that $h(\alpha)\ge c_S$  if $\alpha$ is an algebraic integer in $k$ different from zero and from the
roots of unity, see the introduction of \cite{AD}. If $k/\QQ$ is abelian, we use a theorem of Amoroso and Dvornicich \cite{AD}: $h(\alpha)\ge c_A$ for every nonzero algebraic number $\alpha$ that is not a root of unity and for which $\QQ(\alpha)/\QQ$ is abelian. 
\end{proof}

 The following result is a direct consequence of Minkowski's convex body theorem. A proof can be found in \cite[Chapter I, Theorem 5.3]{neukirch}.

\begin{lemma}\label{mins}
Let $k$ be a number field of degree $d.$ Assume $k$ has discriminant $D_k$ and $r_2$ pairs of complex conjugate embeddings. Let $I$ be a nonzero ideal in the ring of integers $\mathcal{O}_k.$ Assume that for each infinite place $v$ of $k$, we are given a positive number $c_v$  such that
\begin{equation}
    \left(\dfrac{2}{\pi}\right)^{r_2}|D_k|^{1/2}N(I)<\prod_{v|\infty}c_v^{d_v}.
\end{equation}
Then there exists $\alpha\neq 0$ in $I$ such that $|\alpha|_v<c_v$ for all infinite places $v$ of $k$.
\end{lemma}

The next proposition shows that $\rho/(2d)$ is in a sense the correct constant in Theorem \ref{thm:principal}.

\begin{proposition}\label{prop:lower}
Let $c_k=(2/\pi)^{r_2}|D_k|^{1/2}\ge 1$. There is a principal ideal $I$ of $\OO$ with $N(I)\le c_k$ such that every generator $\alpha$ of $I$ satisfies
\begin{equation}\label{eq:lower}
h(\alpha)\ \ge\ \frac{\log N(I)}d+\frac\rho{2d}-\frac1d\log c_k .
\end{equation}
Consequently, if $C(k)$ denotes the least real number such that every principal ideal $I$ of $\OO$ has a generator $\alpha$ with $h(\alpha)\le\frac1d\log N(I)+C(k)$, then
\begin{equation}\label{eq:Ck}
\frac\rho{2d}-\frac1d\log c_k\ \le\ C(k)\ \le\ \max\Big\{0,\ \frac\rho{2d}-\frac{\log2}{(r+1)d}\Big\}.
\end{equation}
\end{proposition}

\begin{proof}
By Lemma \ref{lem:basic}, we can choose $$z=(z_v)_{v|\infty}\in\mathcal H$$ such that $\nrm{z-u}_1\ge\rho$ for all $u\in\Lambda$, and let $B>\log c_k$. Define positive numbers $c_v$ by 
\begin{equation}\label{cv}
    d_v\log c_v=z_v+\frac{d_v}dB.
\end{equation}
 Then $\prod_{v|\infty}c_v^{d_v}=e^B>c_k$, so Lemma \ref{mins} implies that there is a nonzero $\alpha\in\OO$ with $|\alpha|_v<c_v$ for all infinite places $v$. Let 
 \begin{equation}\label{y}
     y=z+\frac Bd(d_v)_{v|\infty}.
 \end{equation}
 Then \eqref {cv} implies that $\ell(\alpha)_v=d_v\log|\alpha|_v<y_v$ for all $v$, hence 
 \begin{equation}\label{ineqyl}
     \nrm{y-\ell(\alpha)}_1=\sum_v(y_v-\ell(\alpha)_v)=B-\log|\Norm_{k/\QQ}(\alpha)|.
 \end{equation}
For every unit $u\in \OO^{\times}$,
\[
\nrm{\ell(\alpha u)}_1\ \ge\ \nrm{y+\ell(u)}_1- \nrm{y-\ell(\alpha)}_1\ \ge\ \nrm{z+\ell(u)}_1-\nrm{y-z}_1-\nrm{y-\ell(\alpha)}_1.
\]
 The choice of $z$,  \eqref{y}, and \eqref{ineqyl} imply that $$\nrm{\ell(\alpha u)}_1 \ge \rho-2B+\log|\Norm_{k/\QQ}(\alpha)|.$$
 Lemma~\ref{lem:id} now implies $$h(\alpha u)\ge\frac{\log|\Norm_{k/\QQ}(\alpha)|}d+\frac{\rho-2B}{2d}$$ for every unit $u\in \OO^{\times}$. Thus, every generator $\gamma$ of the ideal $I=(\alpha)$ satisfies $$h(\gamma)\ge\frac{\log|\Norm_{k/\QQ}(\alpha)|}d+\frac{\rho-2B}{2d}.$$  Let $B$ run through a sequence in $(\log c_k,\,1+\log c_k]$ that decreases to $\log c_k$. There are only finitely many ideals of bounded norm, so some principal ideal $I$ occurs   for infinitely many terms of the sequence. This ideal has $N(I)\le c_k$ and satisfies \eqref{eq:lower}. The lower bound in \eqref{eq:Ck} follows. For the upper bound, let $I$ be a principal ideal. If $I=\OO$, the generator $1$ has height $0$. Otherwise $\log N(I)\ge\log2$, and \eqref{eq:prin} gives a generator with $$h(\alpha)-\frac1d\log N(I)\le\max\{0,\frac\rho{2d}-\frac{\log N(I)}{(r+1)d} \}.$$ This proves the upper bound of \eqref{eq:Ck}.
\end{proof}

The upper bound in \eqref{eq:prin} is attained for infinitely many real quadratic fields (by Dirichlet's theorem, there are infinitely many primes $p\equiv3\pmod4$).

\begin{proposition}\label{prop:realquad}
Let $k=\QQ(\sqrt p)$ with a prime $p\equiv3\pmod4$, and let $\mathfrak p$ be the prime ideal of $\OO$ above $2$. Then $\mathfrak p$ is principal, and the least logarithmic height of a generator of $\mathfrak p$ is $\frac14(\log2+\Reg(k))$.
\end{proposition}
\begin{proof}
We know that $\OO=\ZZ[\sqrt p]$, and $2$ and $p$ are the only ramified primes in $\OO$: $\mathfrak p^2=(2)$ and $(\sqrt p)^2=(p)$. Let $v_0$ and $v_1$ be the infinite places of $k$. We can assume that the fundamental unit $\varepsilon=a+b\sqrt p>1$. We write $x'$ for the conjugate of $x\in k$, and $v_0$ for the infinite place with $|\varepsilon|_{v_0}=\varepsilon>1$. If $\varepsilon\varepsilon'=a^2-pb^2=-1$, then $-1$ would be a square modulo $p$, which is impossible for $p\equiv3\pmod4$. Thus, $a^2=1+pb^2\ge4$, so $a\ge2$, $\varepsilon\ge2+\sqrt3$ and $\Reg(k)=\log\varepsilon>\log2$. The unit lattice of $k$ is $\ZZ(\log\varepsilon,-\log\varepsilon),$ and so the inhomogeneous minimum $\rho=\log\varepsilon$.

 Let $\gamma=1+\varepsilon.$ Then $\gamma'=1+\varepsilon^{-1}=\gamma/\varepsilon$, so $\gamma/\gamma'=\varepsilon$.  In particular $(\gamma)=(\gamma')$, so the ideal $(\gamma)$ is invariant under conjugation. In such an ideal, a split prime and its conjugate occur with the same exponent,  and since an inert prime is generated by a rational prime, we can write $$(\gamma)=(c)\,\mathfrak p^a(\sqrt p)^b$$ with a positive integer $c$ and $a,b\in\{0,1\}$. Then $\mu=\gamma/(c\sqrt p^{\,b})$ generates $\mathfrak p^a$, and $\mu/\mu'=(-1)^b\varepsilon$ because $\sqrt p'=-\sqrt p$. If $a=0$, then $\mu=\pm\varepsilon^n$ for some $n\in\ZZ$, and so $\mu/\mu'=\varepsilon^{2n}\neq\pm\varepsilon$. Hence $a=1$, and $\mathfrak p=(\mu)$ is principal. Then as $\mu\mu'=\pm2$ and $\mu/\mu'=\pm\varepsilon$,  $\mu^2=\pm2\varepsilon$; since $\mu^2>0$ and $\varepsilon>1$, we get $\mu^2=2\varepsilon$. Thus, $|\mu|_{v_0}^2=2\varepsilon$ and $|\mu|_{v_1}^2=|\mu'|^2=2/\varepsilon$. The generators of $\mathfrak p$ are $\pm\mu\varepsilon^n$ ($n\in\ZZ$), and
\[
\ell(\mu\varepsilon^n)=\Big(\tfrac12\log2+\big(n+\tfrac12\big)\Reg(k),\ \ \tfrac12\log2-\big(n+\tfrac12\big)\Reg(k)\Big).
\]
Since $|n+\frac12|\Reg(k)\ge\frac12\Reg(k)>\frac12\log2$, the two coordinates of $\ell(\mu\varepsilon^n)$ have opposite signs, and $\nrm{\ell(\mu\varepsilon^n)}_1=2|n+\frac12|\Reg(k)\ge\Reg(k)$, with equality for $n=0$ or $n=-1$.  Lemma~\ref{lem:id} then implies that the least height of a generator of $\mathfrak p$ is $\frac14(\log2+\Reg(k))$. On the other hand, here $d=2$, $r=1$, $N(\mathfrak p)=2$ and $\rho=\Reg(k)>\log2$, so the right-hand side of \eqref{eq:prin} is $\max\{\frac12\log2,\ \frac14\log2+\frac14\Reg(k)\}=\frac14(\log2+\Reg(k))$. Hence equality holds in \eqref{eq:prin} for $I=\mathfrak p$.
\end{proof}

\section{Quantitative Chinese remainder theorem}\label{section crt}
Given a number field $k$ of degree $d$ over $\mathbb{Q}$ with discriminant $D_k$, pairwise relatively prime ideals $I_1,I_2,\dots,I_n$, and integral elements $\alpha_1,\alpha_2,\dots,\alpha_n,$ the classical Chinese remainder theorem~\cite[Chapter~I, \S4]{lang} gives an element $\alpha \in \mathcal{O}_k$ satisfying a system of congruences:
\begin{equation}\label{eqcrt}
\begin{cases}
    x \equiv \alpha_1 \pmod{I_1} \\
    x \equiv \alpha_2 \pmod{I_2} \\
    \quad \vdots \\
    x \equiv \alpha_n \pmod{I_n}
\end{cases}
\end{equation}
In the familiar case of $k=\mathbb{Q},$ for any integers $a_1,a_2,\dots,a_n$ and pairwise relatively prime positive integers $m_1,m_2,\dots,m_n,$  the system
\begin{equation}
\begin{cases} \label{eqint}
    x \equiv a_1 \pmod{m_1} \\
    x \equiv a_2 \pmod{m_2} \\
    \quad \vdots \\
    x \equiv a_n \pmod{m_n}
\end{cases}
\end{equation}
has a solution $a$ in $[-m/2,m/2],$ where $m=m_1m_2\dots m_n$. In other words, the system \eqref{eqint} has a solution $a$ of absolute value at most $m/2.$ This is true since the Chinese remainder theorem implies the existence of a unique solution to the system \eqref{eqint} mod $m$, and so we can choose it to be in the interval $[-m/2,m/2]$. Generalizing the above case, we will show in Theorem~\ref{thm:name} that we can choose $\alpha$ satisfying the system \eqref{eqcrt} with small height.

We need the following basic property of the height:

\begin{lemma} \label{height}
For any $0\neq \alpha \in \mathcal{O}_k$,
\begin{equation}\label{ineq}
    H(\alpha)\leq \max_{v|\infty}|\alpha|_v.
\end{equation}
\end{lemma}
\begin{proof}
Since $0\neq \alpha \in \mathcal{O}_k$, $|\alpha|_v\leq1$ for all finite places $v.$ We also have that
$$\max_{v|\infty} |\alpha|_v\geq \big (|\mathrm{Norm}_{k/\mathbb{Q}}(\alpha)|\big )^{1/d}\geq 1,$$
and so
$$\max(1,|\alpha|_v)\leq \max_{v|\infty} |\alpha|_v $$
for all infinite places $v$ of $k.$
Thus, if $M=\max_{v|\infty}|\alpha|_v,$ then
\begin{equation*}
\begin{aligned}
H(\alpha) &= \prod_{v|\infty}\ \max(1,|\alpha|_v)^{d_v/d} \\
&\leq \prod_{v|\infty}M^{d_v/d} \\
&= M^{\sum_{v|\infty} d_v/d} \\
&= \max_{v|\infty} |\alpha|_v,
\end{aligned}
\end{equation*}
since $\sum_{v|\infty}d_v=d.$
\end{proof}
Let $k$ be a number field of degree $d\ge2$ with $r_1$ real and $r_2$ complex places, discriminant $D_k$ and ring of integers $\OO$. We follow \cite[Chapter I, \S5]{neukirch} to define an embedding of $k$ into the Minkowski space $\KR$. Let $\sigma$ run through the $d$ embeddings of $k$ into $\CC$, and let
\[
\KR=\big\{z=(z_\sigma)_\sigma\in\CC^d:\ z_{\bar\sigma}=\overline{z_\sigma}\text{ for every }\sigma\big\},
\]
a real vector space of dimension $d$, with the inner product and norms
\begin{equation}\label{inner}
    \langle z,w\rangle=\sum_\sigma z_\sigma\overline{w_\sigma},\qquad\nrm z_2=\Big(\sum_\sigma|z_\sigma|^2\Big)^{1/2},\qquad\nrm z_\infty=\max_\sigma|z_\sigma| .
\end{equation}
It is shown in \cite[Chapter I, \S5]{neukirch} that   $\langle \cdot,\cdot\rangle$ is a real-valued inner product  on $\KR$. Clearly
\begin{equation}\label{eq:norms}
\nrm z_\infty\le\nrm z_2\le\sqrt d\,\nrm z_\infty\qquad(z\in\KR).
\end{equation}
If $k$ has $r_1$ real embeddings $\sigma_1,\dots,\sigma_{r_1}$ and $r_2$ pairs of conjugate complex embeddings $\tau_1,\overline{\tau_1}$, \dots, $\tau_{r_2},\overline{\tau_{r_2}}$, we embed $k$ into $\KR$ by the embedding 
\begin{equation} \label{minem}
    j(x)=\big(\sigma_1(x),\dots,\sigma_{r_1}(x),\ \tau_{1}(x),\overline{\tau_1}(x),\dots,\tau_{r_2}(x),\overline{\tau_{r_2}}(x)\big).
\end{equation}
We write $\nrm\alpha=\nrm{j(\alpha)}_\infty=\max_\sigma|\sigma(\alpha)|$ and $\nrm\alpha_2=\nrm{j(\alpha)}_2$. For a nonzero ideal $I$ of $\OO$, $j(I)$ is a lattice of rank $d$ in $\KR$ of covolume $|D_k|^{1/2}N(I)$ \cite[Chapter~I, Proposition~5.2]{neukirch}. We write $\lambda_1(I)\le\dots\le\lambda_d(I)$ for the successive minima of the lattice $j(I)$ with respect to $\nrm\cdot_2$, and
\begin{equation}\label{infynorm}
\mu(I)=\mu(||\cdot||_{\infty},j(I))=\max_{z\in\KR}\min_{x\in I}\nrm{z-j(x)}_\infty,
\end{equation}
and
\begin{equation}\label{l2norm}
\mu_2(I)=\mu(||\cdot||_{2},j(I))=\max_{z\in\KR}\min_{x\in I}\nrm{z-j(x)}_2
\end{equation}
for the inhomogeneous minima of the lattice $j(I)$ with respect to the distance functions $\nrm\cdot_\infty$ and $\nrm\cdot_2$, and \eqref{eq:norms} implies $\mu(I)\leq \mu_2(I).$ We will give an upper bound for $\mu(I)$ and $\mu_2(I)$ using Banaszczyk's transference theorem.
\begin{theorem}[Banaszczyk {\cite[Theorem~2.2]{Ban}}]\label{thm:ban}
Let $L$ be a lattice of rank $n$ in an $n$-dimensional real inner product space, $\mu(L)$ its inhomogeneous minimum for the associated norm, and $\lambda_1(L^*)$ the length of a shortest nonzero vector of the dual lattice $L^*=\{y:\langle x,y\rangle\in\ZZ\text{ for all }x\in L\}$. Then $\mu(L)\lambda_1(L^*)\le\frac n2$.
\end{theorem}

Banaszczyk states this result for $\RR^n$ with the standard inner product. The general case follows by applying it to $T(L)$, where $T$ is the linear map sending an orthonormal basis to the standard basis: $T$ preserves inner products, so $\mu(T(L))=\mu(L)$, $T(L)^*=T(L^*)$ and $\lambda_1(T(L)^*)=\lambda_1(L^*)$.

\begin{lemma}\label{lem:ban}
With notation as above, we get 
$\mu_2(I)\le\frac{\sqrt d}2\big(|D_k|N(I)\big)^{1/d}$. Consequently $\mu(I)\le\frac{\sqrt d}2\big(|D_k|N(I)\big)^{1/d}$.
\end{lemma}

\begin{proof}
For the given ideal $I$, let $I^\vee=\{b\in k:\Tr_{k/\QQ}(ab)\in\ZZ\text{ for all }a\in I\}$ be its complementary set (relative to the trace) \cite[Chapter~III, \S1]{lang}. It was shown in \cite[Chapter~III, \S1, Proposition 4]{lang} that $I^\vee=I^{-1}\mathfrak d_k^{-1}$, where $\mathfrak d_k$ is the different ideal. Since $\mathfrak d_k$  has norm $|D_k|$ \cite[Chapter~III, \S3, Proposition 14]{lang},  $N(I^\vee)=(|D_k|N(I))^{-1}$.

If $\omega_1,\dots,\omega_d$ is a $\ZZ$-basis of $I$ and $\omega_1^\vee,\dots,\omega_d^\vee$ is the dual basis of $k$ for the (nondegenerate) trace form, then the $\omega_i^\vee$ form a $\ZZ$-basis of $I^\vee$, and $\langle j(\omega_i),\overline{j(\omega_l^\vee)}\rangle=\delta_{il}$ \cite[Chapter~III, \S1, Proposition 1]{lang}. For $a,b\in k$ we have $\langle j(a),\overline{j(b)}\rangle=\sum_\sigma\sigma(ab)=\Tr_{k/\QQ}(ab)$, and $\overline{j(b)}=(\bar\sigma(b))_\sigma\in\KR$. Thus,  $\overline{j(\omega_l^\vee)}$ form the dual basis of the basis $j(\omega_i)$ of $j(I)$, and $j(I)^*=\{\overline{j(b)}:b\in I^\vee\}$.

 Let $b\in I^\vee$ be nonzero. Since $b\in I^\vee$, the fractional ideal $(b)(I^\vee)^{-1}$ is integral, and so $|\Norm_{k/\QQ}(b)|=N((b))\ge N(I^\vee)$. By the inequality between the arithmetic and geometric means of the $d$ numbers $|\sigma(b)|^2$,
\[
\nrm{\overline{j(b)}}_2^2=\sum_\sigma|\sigma(b)|^2\ \ge\ d\,|\Norm_{k/\QQ}(b)|^{2/d}\ \ge\ d\,N(I^\vee)^{2/d}=d\,\big(|D_k|N(I)\big)^{-2/d}.
\]
We showed that every element of the lattice $j(I)^*$ has the form $\overline{j(b)}$ with $b\in I^\vee$. This implies that $\lambda_1(j(I)^*)\geq \sqrt{d}\,\big(|D_k|N(I)\big)^{-1/d}$. Applying Theorem~\ref{thm:ban} to the lattice $j(I)$ in the real inner product space $\KR$ (with $n=d$), we get
\[
\mu_2(I)\le\frac d{2\lambda_1(j(I)^*)}\le\frac d2\cdot\frac{(|D_k|N(I))^{1/d}}{\sqrt d}=\frac{\sqrt d}2\big(|D_k|N(I)\big)^{1/d}.
\]
Finally $\mu(I)\le\mu_2(I)$ by \eqref{eq:norms}.
\end{proof}

Now we can prove the main theorem of this section, a quantitative version of the classical Chinese remainder theorem.
\begin{proof}[Proof of Theorem~\ref{thm:name}]
By Lemma~\ref{lem:ban}, the inhomogeneous minimum of the lattice $j(I)$ with respect to the distance function $\nrm\cdot_{\infty}$ satisfies
\begin{equation} \label{boundmuu}
   \mu(I)\le\frac{\sqrt d}2\big(|D_k|N(I)\big)^{1/d}.
\end{equation}

By the Chinese remainder theorem, there exists an element $\gamma \in \mathcal{O}_k$ satisfying the system of congruences \eqref{eq:system1}.  We will modify $\gamma$ by an element of $I$ to obtain a representative of the same residue class whose archimedean absolute values are uniformly small.

Apply the definition \eqref{infynorm} of $\mu(I)$ to the point $z=j(\gamma)\in\KR$: there exists an element $\beta \in I$ such that
$$\nrm{j(\gamma)-j(\beta)}_{\infty}\leq \mu(I).$$
 Let $\alpha=\gamma-\beta.$ We will check that $\alpha$ satisfies the system \eqref{eq:system1} and has small height.  Indeed, since we choose $\beta\in I=\prod_{i=1}^{n}I_i$, we have $\beta \equiv 0 \pmod{I_i},$ and as $\gamma$ satisfies the system of congruences \eqref{eq:system1},
$$\alpha=\gamma-\beta \equiv \gamma-0 \equiv \alpha_i \pmod{I_i}$$
for all $i\leq n$. Thus, $\alpha$ satisfies the system of congruences \eqref{eq:system1}. Further, $\alpha\neq 0$ since, by assumption, $0$ does not satisfy the system \eqref{eq:system1}. Since $j$ is additive, $j(\alpha)=j(\gamma)-j(\beta)$, and so
\begin{equation}\label{normg}
    |\sigma(\alpha)|\leq \nrm{j(\alpha)}_\infty\le\mu(I)
\end{equation}
for every embedding $\sigma$ of $k$ into $\CC$. Every infinite place $v$ of $k$ is induced by an embedding $\sigma$ of $k$ into $\CC$, and then $|\alpha|_v=|\sigma(\alpha)|$. Hence \eqref{normg} and \eqref{boundmuu} give
$$|\alpha|_v\le\mu(I)\le\frac{\sqrt d}2\big(|D_k|N(I)\big)^{1/d}$$
for all infinite places $v$, which is \eqref{eq:abs}. Finally, since $\alpha$ is a nonzero element of $\OO$, Lemma~\ref{height} implies
$$H(\alpha)\le\max_{v\mid\infty}|\alpha|_v\le\frac{\sqrt d}2\big(|D_k|N(I)\big)^{1/d},$$
which is \eqref{eq:heightcrt}.
\end{proof}

In the remainder of this section, we assume further that the number field $k$ is totally real. We say an element $\alpha\in k$ is totally positive if $\sigma(\alpha)> 0$ for all embeddings $\sigma$ of $k.$
\begin{theorem} \label{thm2}
Let $k$ be a totally real number field of degree $d$ over $\mathbb{Q}$. Assume $k$ has discriminant $D_k.$ Let $I_1,I_2,\dots,I_n$ be pairwise relatively prime nonzero ideals of $\mathcal{O}_k$, and $\alpha_1,\alpha_2,\dots,\alpha_n$ elements of $\mathcal{O}_k.$ Consider the following system of congruences:
\begin{equation} \label{eq:systempos}
\begin{cases}
    x \equiv \alpha_1 \pmod{I_1} \\
    x \equiv \alpha_2 \pmod{I_2} \\
     \quad \vdots \\
    x \equiv \alpha_n \pmod{I_n}
\end{cases}
\end{equation}
Then there exists a totally positive element $\alpha \in \mathcal{O}_k$ satisfying the system \eqref{eq:systempos} such that
\begin{equation}\label{alphavpos6}
    |\alpha|_v\leq 2\sqrt{d}\big(|D_k|N(I)\big)^{1/d},
\end{equation}
and consequently,
\begin{equation}\label{boundalppos}
    H(\alpha)\leq 2\sqrt{d}\big(|D_k|N(I)\big)^{1/d},
\end{equation}
where
$$I=\prod_{i=1}^{n}I_i.$$
\end{theorem}

\begin{proof}
By the classical Chinese remainder theorem, there is
$\gamma\in\mathcal O_k$ satisfying \eqref{eq:systempos}. Let $j(I)$ be the image of $I=\prod_{i=1}^n I_i$ under the  embedding \eqref{minem}, and let
\[
 \mathbf z=(1+\mu(I) )(1,\dots,1)-j(\gamma)\in \KR .
\]
By definition of the inhomogeneous minimum  \eqref{infynorm}, there exists an element $\beta \in I$ such that
$$\|\mathbf z-j(\beta)\|_{\infty}\le \mu(I). $$
Let $\alpha=\gamma+\beta$. Since $\beta\in I$ lies in
every $I_i$, we get $\alpha\equiv\gamma\equiv\alpha_i\pmod{I_i}$ for all $i$. This shows $\alpha$ satisfies the system \eqref{eq:systempos}. Also
\[
 \|(1+\mu(I))(1,\dots,1)-j(\alpha)\|_{\infty}=\|\mathbf z-j(\beta)\|_{\infty}\le\mu(I) ,
\]
that is, $$|1+\mu(I)-\sigma(\alpha)|\le\mu(I) $$ for all embeddings $\sigma$ of $k$, which gives
\begin{equation}\label{posalp}
    1\le\sigma(\alpha)\le2\mu(I) +1.
\end{equation} In particular, $\alpha$ is totally positive. Combining Lemma \ref{lem:ban} with \eqref{posalp}, we get
\begin{equation}\label{mulipos}
   1\le\sigma(\alpha)\leq \sqrt{d}\big(|D_k|N(I)\big)^{1/d}+1\leq 2\sqrt{d}\big(|D_k|N(I)\big)^{1/d}.
\end{equation}
Since $\alpha\ne0$, every infinite place $v$ is induced by some $\sigma$, and $|\alpha|_v=\sigma(\alpha)$, so \eqref{mulipos} gives \eqref{alphavpos6}. Lemma \ref{height} and \eqref{mulipos} imply the bound  \eqref{boundalppos}.\end{proof}

 \section{Generators for nonprincipal ideals}\label{sec nonprin}
We now turn to nonprincipal ideals. Our first goal is to construct one element of small height in an arbitrary ideal; we then construct a second element of small height so that the two elements together generate the ideal.
\begin{lemma}\label{alp}
Let $I$ be a nonzero integral ideal in the ring of integers $\mathcal{O}_k$ of a number field $k$. Assume $k$ has degree $d,$ discriminant $D_k$ and $r_2$ pairs of complex conjugate embeddings. Then there exists a non-zero element $\alpha \in I$ such that
\begin{equation}\label{normalpha}
    |\mathrm{Norm}_{k/\mathbb{Q}}(\alpha)|\leq \left(\dfrac{2}{\pi}\right)^{r_2}|D_k|^{1/2}N(I)
\end{equation}
and
\begin{equation}\label{alpha43}
|\alpha|_v\leq \left(\frac{2}{\pi}\right)^{r_2/d}|D_k|^{1/(2d)} N(I)^{1/d}
\end{equation}
for all infinite places $v$ of $k$. Consequently,
\begin{equation}\label{alpha1}
    H(\alpha)\leq \left(\dfrac{2}{\pi}\right)^{r_2/d}|D_k|^{1/(2d)}N(I)^{1/d}.
\end{equation}
\end{lemma}

\begin{proof}
Let $\epsilon > 0$ be a real parameter.   Set $$c_v = \left(\frac{2}{\pi}\right)^{r_2/d}|D_k|^{1/(2d)} N(I)^{1/d} + \epsilon$$ for all infinite places $v$ of $k$. Then $\prod_{v\mid\infty}c_v^{d_v}>\big(\frac2\pi\big)^{r_2}|D_k|^{1/2}N(I)$, so by Lemma~\ref{mins}, for every $\epsilon > 0$ there exists a non-zero element $\alpha_{\epsilon} \in I$ such that $|\alpha_{\epsilon}|_v < c_v$ for all infinite places $v$ of $k$.

Since $j(I)$ is a lattice in $\KR$, only finitely many $x\in I$ satisfy $|x|_v\le\left(\frac{2}{\pi}\right)^{r_2/d}|D_k|^{1/(2d)} N(I)^{1/d}+1$ for all infinite places $v$, and every $\alpha_\epsilon$ with $0<\epsilon\le1$ is among them. Therefore some non-zero element $\alpha \in I$ equals $\alpha_\epsilon$ for arbitrarily small $\epsilon>0$, and so it satisfies the non-strict inequalities
\[
|\alpha|_v \le \lim_{\epsilon \to 0^+} c_v \quad \text{for all infinite places } v.
\]
Thus, for any infinite place $v$  we have
\begin{equation}\label{alphav}
    |\alpha|_v  \le \left(\frac{2}{\pi}\right)^{r_2/d}|D_k|^{1/(2d)} N(I)^{1/d}.
\end{equation}
Since $|\mathrm{Norm}_{k/\mathbb{Q}}(\alpha)|=\prod_{v\mid\infty}|\alpha|_v^{d_v}$, \eqref{alphav} yields $|\mathrm{Norm}_{k/\mathbb{Q}}(\alpha)| \le \left(\frac{2}{\pi}\right)^{r_2} |D_k|^{1/2} N(I)$. Finally, \eqref{alphav} and Lemma \ref{height} give the bound on $H(\alpha):$

$$H(\alpha)\leq \max_{v|\infty} |\alpha|_v\leq \left(\dfrac{2}{\pi}\right)^{r_2/d}|D_k|^{1/(2d)}N(I)^{1/d}. $$
\end{proof}
We now fix a nonzero element $\alpha \in I$ and find a second element $\beta\in I$ with small height so that $I=(\alpha,\beta).$ The following lemma is a direct application of Theorem~\ref{thm:name}.

\begin{lemma} \label{3.2}
Let $k$ be a number field of degree $d.$ Assume $k$ has discriminant $D_k$. Let $I$ be a nonprincipal ideal in the ring of integers $\mathcal{O}_k.$ Let $\alpha$ be a nonzero element of $I.$ There exists a nonzero $\beta\in I$ such that $I=(\alpha,\beta)$, and
\begin{equation}\label{beta'}
|\beta|_v\leq \frac{\sqrt d}2|D_k|^{1/d}|\mathrm{Norm}_{k/\mathbb{Q}}(\alpha)|^{1/d}
\end{equation}
for all infinite places $v$ of $k.$ Consequently,
\begin{equation}\label{beta}
    H(\beta)\leq \frac{\sqrt d}2|D_k|^{1/d}|\mathrm{Norm}_{k/\mathbb{Q}}(\alpha)|^{1/d}.
    \end{equation}
\end{lemma}

\begin{proof}
Suppose the prime factorization of $I$ is
\begin{equation}\label{I}
    I=\prod_{i=1}^{n}P_i^{a_i},
\end{equation}
where $P_1,\dots,P_n$ are distinct prime ideals in $\mathcal{O}_k$ and $a_i$ is a positive integer for all $1\leq i\leq n.$  Since $\alpha\in I,$  and we assume $I$ is not principal, after relabeling $P_1,\dots,P_n,$ we can assume the prime factorization of $(\alpha)$ to be of the following form:
\begin{equation}\label{factoralpha}
    (\alpha)=P^{a_1}_1\dots P^{a_j}_j P^{b_{j+1}}_{j+1}\dots P^{b_{n}}_{n}Q
\end{equation}
where $b_l>a_l$ for $j+1\leq l\leq n,$ and $Q$ is an ideal of $\mathcal{O}_k$ coprime to $I$.
For each $j< i\leq n,$ choose an element $\pi_i\in P_i\setminus P_i^2.$ The choice of $\pi_i$ implies that for any $a_i\geq 1$, $P_i^{a_i}$ divides $(\pi_i^{a_i})$ but $P_i^{a_i+1}$ does not.
Consider the system of congruences
\begin{equation}\label{eq:system3}
\begin{cases}
    x \equiv 0 \pmod{P_i^{a_i}} & \text{for } 1 \le i \le j, \\
    x \equiv \pi_i^{a_i} \pmod{P_i^{a_i+1}} & \text{for } j+1 \le i \le n, \\
    x \equiv 1 \pmod{Q}.
\end{cases}
\end{equation}

The moduli in \eqref{eq:system3} are pairwise relatively prime. If $Q\neq (1),$ because $x \equiv 1 \pmod{Q}$, $x = 0$ does not satisfy the system \eqref{eq:system3}. If $Q = (1)$, then since $I$ is nonprincipal, $(\alpha) \neq I$, which forces $j < n$. Thus there exists at least one index $i \in \{j+1, \dots, n\}$ for which $x \equiv \pi_i^{a_i} \pmod{P_i^{a_i+1}}$, which is not satisfied by $x = 0$ because $\pi_i^{a_i} \notin P_i^{a_i+1}$.

By Theorem~\ref{thm:name}, there exists a nonzero element $\beta\in \mathcal{O}_k$ satisfying the system \eqref{eq:system3} such that
\begin{equation}\label{betaabs6}
|\beta|_v\leq \frac{\sqrt d}2\big(|D_k|N(J)\big)^{1/d},
\end{equation} for all infinite places $v$ of $k$,
and
\begin{equation}\label{hbeta6}
    H(\beta)\leq \frac{\sqrt d}2\big(|D_k|N(J)\big)^{1/d},
\end{equation}
where $$J=P^{a_1}_1\dots P^{a_j}_{j}P_{j+1}^{a_{j+1}+1}\dots P_n^{a_n+1}Q=IP_{j+1}\dots P_nQ.$$
 Since $(\alpha)=P^{a_1}_1\dots P^{a_j}_j P^{b_{j+1}}_{j+1}\dots P^{b_{n}}_{n}Q,$ and $a_l+1\le b_l$ for $j<l\le n$, $J$ divides $(\alpha),$ and thus
\begin{equation}\label{normj}
    N(J)\leq N((\alpha))=|\mathrm{Norm}_{k/\mathbb{Q}}(\alpha)|.
\end{equation}
Substituting \eqref{normj} into \eqref{betaabs6} and \eqref{hbeta6}, we get
\begin{equation}\label{betaabs2}
    |\beta|_v \leq\frac{\sqrt d}2|D_k|^{1/d}|\mathrm{Norm}_{k/\mathbb{Q}}(\alpha)|^{1/d},
\end{equation} for all infinite places $v$ of $k$, and
\begin{equation}\label{hbeta2}
    H(\beta)\leq \frac{\sqrt d}2|D_k|^{1/d}|\mathrm{Norm}_{k/\mathbb{Q}}(\alpha)|^{1/d}.
\end{equation}

It remains to show that $I = (\alpha, \beta)$. From \eqref{eq:system3}, $\beta \in P_i^{a_i}$ for all $1 \le i \le n$, so $\beta \in I$. For $1 \le i \le j$, $P_i^{a_i} \parallel (\alpha)$, so the $P_i$-exponent in $(\alpha, \beta)$ is $a_i$. For $j+1 \le i \le n$, $\beta \equiv \pi_i^{a_i} \pmod{P_i^{a_i+1}}$ implies $P_i^{a_i} \parallel (\beta)$, so the $P_i$-exponent in $(\alpha, \beta)$ is also $a_i$. Finally, since $\beta \equiv 1 \pmod{Q}$, no prime factor of $Q$ divides $(\beta)$, and thus no prime factor of $Q$ divides $(\alpha,\beta)$. Since every prime ideal dividing $(\alpha,\beta)$ also divides $(\alpha)$, we obtain the prime factorization of $(\alpha,\beta)$ as
$$(\alpha,\beta)=\prod_{i=1}^{n}P_i^{a_i}=I.$$

This shows $I$ is generated by $\alpha$ and $\beta.$
\end{proof}

Choosing $\alpha$ as in Lemma~\ref{alp}, we can obtain bounds for the heights of both generators.

\begin{proof}[Proof of Theorem~\ref{boundgen}]
Choose $\alpha$ as in Lemma~\ref{alp}; we get the bound \eqref{alpha2} directly from Lemma~\ref{alp}. Choose $\beta$ as in Lemma~\ref{3.2}, so that $I=(\alpha,\beta).$ Combining \eqref{normalpha} and \eqref{betaabs2}, we get

\begin{equation}\label{betaabs3}
     |\beta|_v \leq \frac{\sqrt{d}}{2}\left(\dfrac{2}{\pi}\right)^{r_2/d}|D_k|^{3/(2d)}N(I)^{1/d}
\end{equation} for all infinite places $v$ of $k,$ and
$$ H(\beta)\leq \frac{\sqrt{d}}{2}\left(\dfrac{2}{\pi}\right)^{r_2/d}|D_k|^{3/(2d)}N(I)^{1/d}.$$
Finally, since $\alpha$ and $\beta$ are nonzero algebraic integers,
$$H(\alpha, \beta)=\prod_{v|\infty}\max(1,|\alpha|_v,|\beta|_v)^{d_v/d},$$
and combining the bounds in \eqref{alpha43} and  \eqref{betaabs3} for $|\alpha|_v$ and $|\beta|_v$ with the fact that $\frac{\sqrt{d}}{2}|D_k|^{1/d}\ge 1$ (as $|D_k|\ge3$ for $d\ge2$), we get
$$H(\alpha, \beta)\leq \frac{\sqrt{d}}{2}\left(\dfrac{2}{\pi}\right)^{r_2/d}|D_k|^{3/(2d)}N(I)^{1/d}.$$
\end{proof}

\section{Totally positive generators for ideals}\label{sec topos nonprin}
In this section, we assume $k$ is totally real, and so $r_2=0.$
In parallel with the work of Fukshansky and Wang~\cite{fukshansky2}, we consider totally positive generators of an ideal $I$ as an $\mathcal{O}_k$-module. We will show that any nonzero ideal $I$ in $\mathcal{O}_k$ can be generated by two totally positive elements with small height.

Our first goal is to find a totally positive element $\alpha$ in $I$ with small height.
\begin{lemma}
\label{alppos}
Let $k$ be a totally real number field of degree $d$ and discriminant $D_k$. Let $I$ be a nonzero ideal in the ring of integers $\mathcal{O}_k.$ Then there exists a totally positive element $\alpha$ in $I$ such that
\begin{equation}\label{normalphapos}
   |\mathrm{Norm}_{k/\mathbb{Q}}(\alpha)|\leq (2\sqrt{d})^d |D_k|N(I),
\end{equation}
\begin{equation}\label{placepos}
    |\alpha|_v\leq 2\sqrt{d} |D_k|^{1/d}N(I)^{1/d}
\end{equation}
for all infinite places $v$ of $k,$ and
\begin{equation}\label{alpha1pos}
   H(\alpha)\leq 2\sqrt{d} |D_k|^{1/d}N(I)^{1/d}.
\end{equation}
\end{lemma}
\begin{proof}
Applying Theorem \ref{thm2} to the congruence $x\equiv 0 \pmod I$, we get   a totally positive element  $\alpha\in I$ such that 
\begin{equation}\label{alpha+}
    |\alpha|_v\leq 2\sqrt{d} |D_k|^{1/d}N(I)^{1/d}
\end{equation}  for all infinite places $v$ of $k$.
  This implies $$|\mathrm{Norm}_{k/\mathbb{Q}}(\alpha)|\leq (2\sqrt{d})^d |D_k|N(I).$$ 
  
  Finally,  Lemma \ref{height} and \eqref{alpha+} imply that
  $$H(\alpha)\leq 2\sqrt{d} |D_k|^{1/d}N(I)^{1/d}.  $$
  \end{proof}

   We will now fix a totally positive element $\alpha \in I$ and find a second totally positive element $\beta\in I$ with small height so that $I=(\alpha,\beta).$

\begin{lemma} \label{82}
Let $k$ be a totally real number field of degree $d$ with discriminant $D_k.$ Let $I$ be a nonzero ideal in the ring of integers $\mathcal{O}_k.$
 Let $\alpha $ be an arbitrary totally positive element of $I.$ There exists a totally positive $\beta\in I$ such that $I=(\alpha,\beta)$,
    \begin{equation}\label{betaposv}
         |\beta|_v\leq 2\sqrt{d}|D_k|^{1/d}|\mathrm{Norm}_{k/\mathbb{Q}}(\alpha)|^{1/d},
    \end{equation} and consequently,
\begin{equation}
   H(\beta)\leq 2\sqrt{d}|D_k|^{1/d}|\mathrm{Norm}_{k/\mathbb{Q}}(\alpha)|^{1/d}.
\end{equation}

\end{lemma}
\begin{proof}
The proof is similar to that of Lemma~\ref{3.2}.
Suppose that the prime factorization of $I$ is
\begin{equation}\label{Ipos}
    I=\prod_{i=1}^{n}P_i^{a_i},
\end{equation}
where $P_1,\dots,P_n$ are distinct prime ideals in $\mathcal{O}_k$ and $a_i$ is a positive integer for all $1\leq i\leq n.$  Since $\alpha\in I,$  after relabeling $P_1,\dots,P_n,$ we can assume that the prime factorization of $(\alpha)$ is of the following form:

\begin{equation}\label{factoralphapos}
    (\alpha)=P^{a_1}_1\dots P^{a_j}_j P^{b_{j+1}}_{j+1}\dots P^{b_{n}}_{n}Q
\end{equation}
where $b_l>a_l$ for $j+1\leq l\leq n,$ and $Q$ is an ideal of $\mathcal{O}_k$ coprime to $I$.
For each $j< i\leq n,$ choose an element $\pi_i\in P_i\setminus P_i^2.$ The choice of $\pi_i$ implies that for any $a_i\geq 1$, $P_i^{a_i}$ divides $(\pi_i^{a_i})$ but $P_i^{a_i+1}$ does not.

Consider the system of congruences
\begin{equation}\label{eq:system4}
\begin{cases}
    x \equiv 0 \pmod{P_i^{a_i}} & \text{for } 1 \le i \le j, \\
    x \equiv \pi_i^{a_i} \pmod{P_i^{a_i+1}} & \text{for } j+1 \le i \le n, \\
    x \equiv 1 \pmod{Q}.
\end{cases}
\end{equation}
By Theorem~\ref{thm2}, there exists a totally positive element $\beta\in \mathcal{O}_k$ satisfying the system \eqref{eq:system4} such that
\begin{equation}\label{betaabspos}
|\beta|_v\leq 2\sqrt{d}|D_k|^{1/d} N(J)^{1/d},
\end{equation}
for all infinite places $v$ of $k$,
and
\begin{equation}\label{hbetapos}
    H(\beta)\leq 2\sqrt{d}|D_k|^{1/d} N(J)^{1/d},
\end{equation}
where $$J=P^{a_1}_1\dots P^{a_j}_{j}P_{j+1}^{a_{j+1}+1}\dots P_n^{a_n+1}Q=IP_{j+1}\dots P_nQ.$$
 Since $(\alpha)=P^{a_1}_1\dots P^{a_j}_j P^{b_{j+1}}_{j+1}\dots P^{b_{n}}_{n}Q,$ and $a_l+1\le b_l$ for $j<l\le n$, $J$ divides $(\alpha),$ and thus

\begin{equation}\label{normjpos}
    N(J)\leq N((\alpha))=|\mathrm{Norm}_{k/\mathbb{Q}}(\alpha)|.
\end{equation}

Substituting \eqref{normjpos} into \eqref{betaabspos} and \eqref{hbetapos}, we get
\begin{equation}\label{betaabs2pos}
    |\beta|_v \leq 2\sqrt{d}|D_k|^{1/d} |\mathrm{Norm}_{k/\mathbb{Q}}(\alpha)|^{1/d},
\end{equation} for all infinite places $v$ of $k$, and
\begin{equation}\label{hbeta2pos}
    H(\beta)\leq 2\sqrt{d}|D_k|^{1/d} |\mathrm{Norm}_{k/\mathbb{Q}}(\alpha)|^{1/d}.
\end{equation}

It remains to show that $I = (\alpha, \beta)$.  We have $v_{P_i}(\beta)\ge a_i$ for all $i$, so $\beta\in I$ and $(\alpha,\beta)\subseteq I$.
Compare valuations at primes $P$ dividing $(\alpha)$:
If  $P=P_i$, $i\le j$: $v_P(\alpha)=a_i$ and $v_P(\beta)\ge a_i$, so the minimum is $a_i$;
If $P=P_\ell$, $\ell>j$: $v_P(\beta)=a_\ell<b_\ell=v_P(\alpha)$, so the minimum is $a_\ell$;
If $P\mid Q$: $\beta\equiv1\pmod P$, so $v_P(\beta)=0$ and the minimum is $0$.
At primes not dividing $(\alpha)$ the minimum is $0$. Hence $v_P((\alpha,\beta))=v_P(I)$ for all $P$. This shows $I = (\alpha, \beta)$.

\end{proof}

Choosing $\alpha$ as in Lemma~\ref{alppos}, we obtain the analogue of Theorem \ref{boundgen} for totally positive generators of an ideal.
\begin{proof}[Proof of Theorem \ref{boundgenpos}]
    Choose a totally positive $\alpha$ as in  Lemma \ref{alppos},
    we get the height bound for $\alpha:$
    \begin{equation}\label{posplacea}
          |\alpha|_v\leq 2\sqrt{d} |D_k|^{1/d}N(I)^{1/d}
    \end{equation}
   and
    $$H(\alpha)\leq 2\sqrt{d}  |D_k|^{1/d}N(I)^{1/d}.$$
Choose a totally positive $\beta$ as in Lemma \ref{82}. Then we get that $I=(\alpha,\beta).$ Combining  \eqref{normalphapos} and \eqref{betaposv}, we get the height bound for $\beta:$
\begin{equation}\label{posplaceb}
     |\beta|_v\leq 4d|D_k|^{2/d}N(I)^{1/d}
\end{equation}
and
$$ H(\beta)\leq 4d|D_k|^{2/d}N(I)^{1/d} .$$
Finally, since $\alpha$ and $\beta$ are nonzero algebraic integers,
$$H(\alpha, \beta)=\prod_{v|\infty}\max(1,|\alpha|_v,|\beta|_v)^{d_v/d},$$
and combining the bounds in \eqref{posplacea} and \eqref{posplaceb} for $|\alpha|_v$ and $|\beta|_v$ with the fact that $$2\sqrt d|D_k|^{1/d}\le4d|D_k|^{2/d},$$ we get
$$H(\alpha, \beta)\leq 4d|D_k|^{2/d}N(I)^{1/d}.$$
\end{proof}

\section{Counting generators of bounded height for principal ideals}\label{countprin}
In this section, we  want to count the number of generators of bounded height for a principal ideal $I\subset \OO$. This can be done using a counting principle of Widmer \cite[Theorem~5.4]{Wid}.  We keep the notation of Section~\ref{sec:principal}: $\ell$ is the logarithmic
embedding defined in \eqref{logembed}, $\Lambda=\ell(\OO^\times)$ is the unit lattice in
$\mathcal H=\{z\in\RR^{r+1}:\sum_v z_v=0\}$, $K=\{z\in\mathcal H:\nrm z_1\le1\}$,
$\pi:\RR^{r+1}\to\RR^r$ deletes the coordinate at $v_0$, $\Gamma=\pi(\Lambda)$,
and $w_k$ is the number of roots of unity in $k$.
\begin{definition}
Let $n\ge2$. A set $Z\subseteq\RR^n$ is in $\mathrm{Lip}(n,M,L)$ if it is covered by the images of $M$ maps $\phi_1,\dots,\phi_M:[0,1]^{n-1}\to\RR^n$ satisfying $\nrm{\phi_i(s)-\phi_i(t)}_2\le L\nrm{s-t}_2$ for all $s,t\in[0,1]^{n-1}$ and all $i\leq M$.
\end{definition}

\begin{theorem}[Widmer {\cite[Theorem~5.4]{Wid}}]\label{thm:widmer}
Let $\Gamma\subseteq\RR^n$ be a lattice with successive minima $\lambda_1\le\dots\le\lambda_n$ with respect to the Euclidean unit ball, and let $Z\subseteq\RR^n$ be a bounded set such that $\partial Z$ is in $\mathrm{Lip}(n,M,L)$. Then $Z$ is measurable and
\[
\Big|\#(Z\cap\Gamma)-\frac{\mathrm{Vol}(Z)}{\det\Gamma}\Big|\ \le\ M\,n^{3n^2/2}\max_{0\le i<n}\frac{L^i}{\lambda_1\cdots\lambda_i},
\]
where the term with $i=0$ is $1$.
\end{theorem}

The same bound holds for any translate $x+\Gamma$ of $\Gamma\subset \RR^{n}$, because $\#(Z\cap(x+\Gamma))=\#((Z-x)\cap\Gamma)$, $\mathrm{Vol}(Z-x)=\mathrm{Vol}(Z)$, and $\partial(Z-x)=\partial Z-x$ is covered by the maps $\phi_i-x$, which have the same Lipschitz constant.

\begin{lemma}\label{lipschitz}
 Let $r\ge2$, let $ u\in \RR^{r}$ be a nonzero vector, $T\ge0$, and $c\in\RR$. Let $\langle \cdot,\cdot\rangle$ be the standard inner product of $\RR^{r}$. Let $$F=\Big\{y\in\RR^{r}:\nrm{y}_2\leq T, \langle u,y\rangle= c \Big\}.$$ Then $F\in \mathrm{Lip}(r,1,2T)$.
\end{lemma}
\begin{proof}
 Let $W=u^\perp$ be the orthogonal complement of $u$, with orthonormal basis $e_1,\dots,e_{r-1}$. Let $p=c u/\nrm{u}_2^2,$ so that $\langle u,p\rangle=c$ and $p\perp W$. Every $y\in F$ satisfies $\langle u,y\rangle=c=\langle u,p\rangle$, and so $y-p\in W$. This shows that $y$ can be written as $y=p+\sum_ix_ie_i$ with $x_i=\langle y-p,e_i\rangle$, and hence, since $p\perp W$,
\[
\nrm y_2^2=\nrm p_2^2+\textstyle\sum_ix_i^2 .
\]
This implies $|x_i|\le\nrm y_2\le T$ for $y\in F$. Hence $F$ is contained in the image of
\[
\phi:[0,1]^{r-1}\to\RR^r,\qquad\phi(t)=p+T\sum_{i=1}^{r-1}(2t_i-1)\,e_i,
\]
and $\nrm{\phi(s)-\phi(t)}_2=2T\nrm{s-t}_2$ because the $e_i$ are orthonormal. This proves the lemma.
\end{proof}

\begin{proof}[Proof of Theorem~\ref{prop:count} for $r\ge2$]
 Every nonzero $\alpha\in I$ satisfies $H(\alpha)\ge N(I)^{1/d}$, so $\mathcal N_I(X)=0$ for $X<N(I)^{1/d}$; this is why we may assume that $X\ge N(I)^{1/d}$. Put $$T=2d\log X-\log N(I) \geq \log N(I)$$ and $$ B(T)=\Big\{z\in\RR^{r+1}:\ \sum_vz_v=\log N(I),\ \nrm z_1\le T\Big\}.$$ Suppose $I=(\gamma)$ with $\gamma \in \OO$, then the generators of $I$ are the elements $\alpha=\gamma u$ with $u\in\OO^\times$. The logarithmic embedding $\ell$ sends the generators onto the translate $\ell(\gamma)+\Lambda$, and each fiber of this map has exactly $w_k$ elements, because the kernel of $\ell$ on $\OO^\times$ is the group of roots of unity. Each generator satisfies $\sum_v\ell(\alpha)_v=\log|\Norm(\alpha)|=\log N(I)$, and by Lemma~\ref{lem:id}, $H(\alpha)\le X$ is equivalent to $\nrm{\ell(\alpha)}_1\le T$. Thus a generator $\alpha$ of $I$ satisfies $H(\alpha)\leq X$ if and only if $\ell(\alpha)\in B(T)$, and
 \[
\mathcal N_I(X)=w_k\cdot\#\big(B(T)\cap(\ell(\gamma)+\Lambda)\big).
\] Since $\pi$ is injective on the hyperplane $\{\sum_vz_v=\log N(I)\}$, we get
$$
\mathcal N_I(X)=w_k\cdot\#\big(Z\cap(\pi(\ell(\gamma))+\Gamma)\big),$$
where $ Z=\pi\big(B(T)\big)\subseteq\RR^r$ and $\pi\big(\ell(\gamma)\big)+\Gamma$ is a translate of the lattice $\Gamma \subset \RR^{r}$.

Clearly, $Z$ is bounded, since if $y=\pi(z)$ with $z\in B(T)$, then $\nrm y_2\le\nrm y_1\le\nrm z_1\le T$. We now want to show that the boundary of $Z$ is in $\mathrm{Lip}(r,2^{r+1},2T)$. Let $\epsilon=(\epsilon_v)\in \{\pm1\}^{r+1}.$ Then $\nrm z_1=\max_\epsilon\sum_v\epsilon_vz_v$, and hence the set $B(T)$ consists of the $z$ with $\sum_vz_v=\log N(I)$ and $\sum_v\epsilon_vz_v\le T$ for all $\epsilon$. Let $y=\pi(z)$. Since $\sum_vz_v=\log N(I)$ we have $z_{v_0}=\log N(I)-\sum_{v\ne v_0}y_v$, so
\[
\sum_v\epsilon_vz_v=\epsilon_{v_0}\log N(I)+\langle u_\epsilon,y\rangle,\qquad u_\epsilon=(\epsilon_v-\epsilon_{v_0})_{v\ne v_0}.
\]
This shows that
$$
Z=\{y\in\RR^r:\ \langle u_\epsilon,y\rangle\le c_\epsilon\ \text{for all }\epsilon\in \{\pm1\}^{r+1}\},\qquad c_\epsilon=T-\epsilon_{v_0}\log N(I)\ (\ge0).$$
For $\epsilon=\pm(1,\dots,1)$, we have $u_\epsilon=0$, and the inequality $0\le T\mp\log N(I)$ always holds. Thus, we only have to consider the remaining $2^{r+1}-2$ inequalities for which $u_\epsilon\ne0$. If $y\in\partial Z$, then $y\in Z$ (as $Z$ is closed), and some inequality $\langle u_\epsilon,y\rangle\le c_\epsilon$ with $u_\epsilon\ne0$ is an equality; otherwise all of them hold on a neighbourhood of $y$ and $y$ is an interior point. Recall that all elements $y\in Z$ satisfy $\nrm{y}_2\leq T$. So $\partial Z$ is covered by the sets
$$F_{\epsilon}=\Big\{y\in\RR^{r}:\nrm{y}_2\leq T, \langle u_{\epsilon},y\rangle= c_\epsilon \Big\}\qquad(u_\epsilon\ne0).$$
Since there are fewer than $2^{r+1}$ choices for $\epsilon$, and Lemma~\ref{lipschitz} shows that $F_{\epsilon}\in \mathrm{Lip}(r,1,2T),$ $\partial Z$ is in $\mathrm{Lip}(r,2^{r+1},2T)$.

We can now apply Theorem~\ref{thm:widmer} for the translate $\pi(\ell(\gamma))+\Gamma$, with $n=r$, $M=2^{r+1}$, $L=2T$ and $\det\Gamma=\Reg(k)$ (by the definition of the regulator):
\begin{equation}\label{eq:vol0}
\begin{aligned}
\Big|\frac{\mathcal N_I(X)}{w_k}-\frac{\mathrm{Vol}(Z)}{\Reg(k)}\Big|
&\ \le\ 2^{r+1}r^{3r^2/2}\max_{0\le i<r}\frac{(2T)^i}{\lambda_1\cdots\lambda_i} \\
&\ \le\ 2^{r+1}r^{3r^2/2}\max\Big\{1,\Big(\frac{2T}{\lambda_1(\Gamma)}\Big)^{r-1}\Big\}.
\end{aligned}
\end{equation}
Here we use $\lambda_i\ge\lambda_1$, so that $$\frac{(2T)^i}{\lambda_1\cdots\lambda_i}\le\Big(\frac{2T}{\lambda_1(\Gamma)}\Big)^i\le\max\Big\{1,\Big(\frac{2T}{\lambda_1(\Gamma)}\Big)^{r-1}\Big\}$$ for $0\le i\le r-1$.

Let $c=\frac{\log N(I)}{r+1}(1,\dots,1)$, then $\sum_vc_v=\log N(I)$ and, since $\log N(I)\ge0$, $\nrm c_1=\log N(I)$. Translation by $-c$ maps the hyperplane $\{\sum_vz_v=\log N(I)\}$ onto $\mathcal H$ and preserves volumes (after $\pi$); in particular $\mathrm{Vol}(\pi(B(T)-c))=\mathrm{Vol}(Z)$.
We claim that
\begin{equation}\label{volineq}
 (T-\log N(I))K\ \subseteq\ B(T)-c\ \subseteq\ (T+\log N(I))K.
\end{equation}
Indeed, if $w\in(T-\log N(I))K$, then $\sum_vw_v=0$ and $\nrm w_1\le T-\log N(I)$. Put $z=w+c$. Then
$$\sum_vz_v=\sum_vw_v+\sum_vc_v=\log N(I),$$ and
$$\nrm z_1\le\nrm w_1+\nrm c_1\le(T-\log N(I))+\log N(I)=T.$$ Thus, $z\in B(T)$, and $w=z-c\in B(T)-c$. If $z\in B(T)$, put $w=z-c$. Then $\sum_vw_v=\log N(I)-\log N(I)=0$, so $w\in\mathcal H$, and
\[
\nrm w_1\le\nrm z_1+\nrm c_1\le T+\log N(I) .
\]
Thus $w\in(T+\log N(I))K$.

From \eqref{volineq}, applying the linear map $\pi$ and using $\mathrm{Vol}(\pi(sK))=s^r\,\mathrm{Vol}(\pi(K))$ for $s\ge0$, we get
\begin{equation}\label{eq:vol}
\mathrm{Vol}(\pi(K))(T-\log N(I))^r\ \le\ \mathrm{Vol}(Z)\ \le\ \mathrm{Vol}(\pi(K))(T+\log N(I))^r.
\end{equation}

Substituting $T=2d\log X-\log N(I)$ into \eqref{eq:vol}, we get
\begin{equation}\label{eq:vol2}
 \mathrm{Vol}(\pi(K))\big(2d\log X-2\log N(I)\big)^r\ \le\ \mathrm{Vol}(Z)\ \le\ \mathrm{Vol}(\pi(K))\big(2d\log X\big)^r.
\end{equation}
Since $d\log X\ge\log N(I)$ and by the mean value theorem, $$(2d\log X)^r-(2d\log X-2\log N(I))^r\le2r\log N(I)\,(2d\log X)^{r-1},$$ and so
\begin{equation}\label{eq:vol3}
 \Big|\frac{\mathrm{Vol}(Z)}{\Reg(k)}-\frac{\mathrm{Vol}(\pi(K))}{\Reg(k)}\,(2d\log X)^r\Big|\ \le\ \frac{2\mathrm{Vol}(\pi(K))\,r\log N(I)}{\Reg(k)}\,(2d\log X)^{r-1}.
\end{equation}
Combining \eqref{eq:vol0} with \eqref{eq:vol3}, and bounding $T$ by $2d\log X$, we get
\begin{equation}\label{errorprin}
\begin{aligned}
&\Big|\mathcal N_I(X)-\frac{w_k\mathrm{Vol}(\pi(K))}{\Reg(k)}\,(2d\log X)^r\Big| \\
&\quad\le \frac{2w_k\mathrm{Vol}(\pi(K))\,r\log N(I)}{\Reg(k)}\,(2d\log X)^{r-1} \\
&\qquad + w_k\,2^{r+1}r^{3r^2/2}\max\Big\{1,\Big(\frac{4d\log X}{\lambda_1(\Gamma)}\Big)^{r-1}\Big\}.
\end{aligned}
\end{equation}

Finally, substituting $ \mathrm{Vol}\big(\pi(K)\big)=\frac{(2r)!}{2^r\,(r!)^3}$ \eqref{volk} into \eqref{errorprin}, we get, for every $X\ge N(I)^{1/d}$,
\begin{equation}\label{errorunit}
\begin{aligned}
\Big|\mathcal N_I(X)-\frac{w_k\,(2r)!}{(r!)^3\Reg(k)}\,(d\log X)^r\Big|\ \le\ {}&\frac{(2r)!}{(r!)^3}\frac{w_k\,r\log N(I)}{\Reg(k)}\,(d\log X)^{r-1}\\
&+\ w_k\,2^{r+1}r^{3r^2/2}\max\Big\{1,\Big(\frac{4d\log X}{\lambda_1(\Gamma)}\Big)^{r-1}\Big\},
\end{aligned}
\end{equation}
where $\lambda_1(\Gamma)$ is the Euclidean length of a shortest nonzero vector of $\Gamma$. The right-hand side is $O_{k,N(I)}\big((\log X)^{r-1}\big)$ as $X\to\infty$, and since $\mathcal N_I(X)=0$ for $X<N(I)^{1/d}$, this proves Theorem~\ref{prop:count} for $r\ge2$.
\end{proof}

When $k$ has unit rank $r=1$, let $\varepsilon$ be a fundamental unit. Then the vector \[\ell(\varepsilon)=(d_{v_0}\log|\varepsilon|_{v_0},\,d_{v_1}\log|\varepsilon|_{v_1})\] has coordinate sum $0$, and \[\Reg(k)=|d_{v_1}\log|\varepsilon|_{v_1}|=|d_{v_0}\log|\varepsilon|_{v_0}|.\] Hence
\[
\Lambda=\ZZ\,(-\Reg(k),\Reg(k)),\qquad \Gamma=\pi(\Lambda)=\Reg(k)\ZZ\subset\RR .
\]
\begin{proposition}\label{prop:r1}
Let $k$ be a number field of degree $d$ with $w_k$ roots of unity. Assume that $k$ has unit rank $r=1$ and regulator $\Reg(k)$, let $I=(\gamma)$ be a principal ideal of $\OO$, and let $X\ge N(I)^{1/d}$. Put $T=2d\log X-\log N(I)$. Then $\mathcal N_I(X)/w_k$ equals $\lfloor T/\Reg(k)\rfloor$ or $\lfloor T/\Reg(k)\rfloor+1$. 
\end{proposition}

\begin{proof}
 
Put $x_\gamma=d_{v_1}\log|\gamma|_{v_1}$. Then $\ell(\gamma)=(\log N(I)-x_\gamma,x_\gamma)$, because the coordinates of $\ell(\gamma)$ sum to $\log|\Norm_{k/\QQ}(\gamma)|=\log N(I)$. Replacing $\varepsilon$ by $\varepsilon^{-1}$ if necessary, we may assume $d_{v_1}\log|\varepsilon|_{v_1}=\Reg(k)$, so that $\ell(\varepsilon)=(-\Reg(k),\Reg(k))$. Every unit can be written uniquely as $\zeta\varepsilon^m$ with $\zeta$ a root of unity and $m\in\ZZ$. Hence the generators of $I$ are $\alpha=\zeta\varepsilon^m\gamma$, each written uniquely, and
\[
\ell(\alpha)=\ell(\gamma)+m\,\ell(\varepsilon)=(\log N(I)-x,\ x),\qquad x=x_\gamma+m\Reg(k).
\]

By Lemma~\ref{lem:id}, $2d\,h(\alpha)=\log N(I)+\nrm{\ell(\alpha)}_1$, so 
$H(\alpha)\le X$ if and only if $|\log N(I)-x|+|x|\le T$.
Since $X\ge N(I)^{1/d}$, we have $T\ge\log N(I)\ge0$, and so the inequality
\[
|\log N(I)-x|+|x|\le T\]
 is equivalent to
\begin{equation}\label{boundm}
    \log N(I)-d\log X=\frac{\log N(I)-T}2\le x=x_{\gamma}+m\Reg(k)\le\frac{\log N(I)+T}2=d\log X.
\end{equation}

Indeed, the quantity $|\log N(I)-x|+|x|$ is $2x-\log N(I)$ for $x\ge\log N(I)$, it is $\log N(I)-2x$ for $x\le0$, and it is $\log N(I)\le T$ for $0\le x\le\log N(I)$.
Each $m$ satisfying \eqref{boundm} gives exactly $w_k$ generators of $I$, one for each root of unity $\zeta$. The closed interval in \eqref{boundm} has length $T$, so it contains $\lfloor T/\Reg(k)\rfloor$ or $\lfloor T/\Reg(k)\rfloor+1$ points of $x_\gamma+\Reg(k)\ZZ$. This shows that $\mathcal N_I(X)/w_k$ equals $\lfloor T/\Reg(k)\rfloor$ or $\lfloor T/\Reg(k)\rfloor+1$.
\end{proof}

Proposition~\ref{prop:r1} proves Theorem~\ref{prop:count} for $r=1$. Indeed, it gives $T/\Reg(k)-1<\mathcal N_I(X)/w_k\le T/\Reg(k)+1$, and $T/\Reg(k)=2d\log X/\Reg(k)-\log N(I)/\Reg(k)$, so
\[
\Big|\mathcal N_I(X)-\frac{2w_kd\log X}{\Reg(k)}\Big|\le w_k\Big(1+\frac{\log N(I)}{\Reg(k)}\Big)\qquad(X\ge N(I)^{1/d}),
\]
and $\frac{2w_kd\log X}{\Reg(k)}$ is the main term of \eqref{eq:countintro} for $r=1$.

\section{Counting $n$-tuple generators for an ideal}\label{countntuple}
Throughout this section, fix a number field $k$ of degree $d\ge 2.$ Assume $k$ has ring of integers $\mathcal{O}_k,$ discriminant $D_k,$ $r_1$ real places and $r_2$ complex places. Let $I$ be a nonzero ideal of $\mathcal{O}_k$. We apply results of Widmer~\cite{widmer} to count the $n$-tuples of elements of $I$ of height at most $X$, that generate $I$.

For an integer $n>1$ and a real number $X>1$, we define the counting function
\begin{equation}\label{N(i,x)}
N(I,n, X) = \left| \left\{(0,\dots,0)\neq  (\alpha_1, \dots, \alpha_n)  \in I^n: H(\alpha_1,\dots,\alpha_n)\leq X\right\} \right|.
\end{equation}
Here,  $H(\alpha_1,\dots,\alpha_n)$ is defined as in \eqref{wh}.
Since the $\alpha_i$ are algebraic integers, the factors at the finite places are all equal to $1$, so for $(\alpha_1,\dots,\alpha_n)\in I^n$ the condition $H(\alpha_1,\dots,\alpha_n)\le X$ is equivalent to
\[
\prod_{v\mid\infty}\max(1,|\alpha_1|_v,\dots,|\alpha_n|_v)^{d_v}\le X^d.
\]
Define the set
\begin{multline*}
Z(T) = \Big\{ (\mathbf{z}^{(1)},\dots, \mathbf{z}^{(n)}) \in \left(\mathbb{R}^{r_1} \times \mathbb{C}^{r_2}\right)^n:\prod_{i=1}^{r_1+r_2}\max\left(1, |z^{(1)}_i|,\dots,|z^{(n)}_i|\right)^{d_i} \le T \Big\},
\end{multline*}
where $\mathbf{z}^{(l)}=(z^{(l)}_1,\dots,z^{(l)}_{r_1+r_2})$, and $d_i=1$ for $i\le r_1$, $d_i=2$ for $i>r_1$.

Using a counting argument for points in the intersection of a lattice and a compact set, Widmer proved  \cite[Eq.~(2.4)]{widmer}
\begin{equation}\label{N(I,2,X)}
\begin{aligned}
&\left| N(I,n, X) - \frac{2^{nr_2} \mathrm{vol}(Z(X^d))}{\left(|D_k|^{1/2} N(I)\right)^n} \right|\\
&\qquad\le c(n,d) \left( \frac{X}{N(I)^{1/d}} \right)^{nd-1}
(\log X)^{r_1+r_2-1},
\end{aligned}
\end{equation}
where $c(n,d)$ is a constant depending only on $n$ and $d$.

The explicit formula for $\mathrm{vol}(Z(T))$ for $T\ge1$ is \cite[Lemma~16.2]{widmer}
\begin{equation}\label{volZ}
    \mathrm{vol}(Z(T)) = {2^{nr_1} \pi^{nr_2}}T^{n} \sum_{i=0}^{r_1+r_2-1} c_i  (\log T^n)^i, \quad c_i = \frac{1}{i!} \binom{r_1+r_2-1}{i}.
\end{equation}
In particular, putting $T=X^d$ and $P(x)=\sum_{i=0}^{r_1+r_2-1}c_ix^i$, we have
\begin{equation}\label{volZX}
\mathrm{vol}(Z(X^d))=2^{nr_1}\pi^{nr_2}X^{nd}P(\log X^{nd}).
\end{equation}
We now want to count the number
\begin{equation}\label{countI}
    N^*(I,n, X) = \# \{ (\alpha_1,\dots, \alpha_n) \in I^n \mid (\alpha_1,\dots, \alpha_n) = I \text{ and } H(\alpha_1,\dots, \alpha_n) \le X \}.
\end{equation}

Following Schanuel~\cite{schanuel}, we use M\"obius inversion. Recall the definition of the M\"obius function of $k$:
$\mu_k(\mathcal{O}_k)=1$, $\mu_k(J)=0$ if $J$ is not square-free, and
\[
\mu_k(P_1 \cdots P_m) = (-1)^m
\]
for pairwise distinct primes $P_1,\dots, P_m$.
The M\"obius function is multiplicative and satisfies $\sum_{J|I} \mu_k(J)=0$ if $I\neq (1)$ and $\sum_{J|I} \mu_k(J)=1$ otherwise.
We also have
$$\sum_{{(0)\neq} I\subset \mathcal{O}_k}\frac{\mu_k(I)}{N(I)^s}=\frac{1}{\zeta_k(s)}$$ for $\Re s>1,$ where $\zeta_k(s)$ is the Dedekind zeta function of $k.$ For more information about the M\"obius function of $k$, see \cite{schanuel}.

\begin{theorem}\label{lem:countgen_explicit}
Let $k$, $I$ and $n$ be as in Theorem~\ref{thm:tupleintro}, and let $X>N(I)^{1/d}$. Then
\begin{equation}\label{counttuple}
\begin{aligned}
&\left| N^*(I,n,X) - \frac{2^{n(r_1+r_2)} \pi^{nr_2} X^{nd} P(\log X^{nd})}{|D_k|^{n/2} N(I)^n \zeta_k(n)} \right|\\
&\qquad\le E(I,n,X),
\end{aligned}
\end{equation}
where $P(x) = \sum_{i=0}^{r_1+r_2-1} c_i x^i$ with $c_i = \frac{1}{i!}\binom{r_1+r_2-1}{i}$, and $E(I,n,X)$ is the explicit error bound
\begin{equation}\label{errorterm}
\begin{aligned}
      E(I,n,X)= &\left(\frac{X}{N(I)^{1/d}}\right)^{nd-1}P(\log X^{nd})\\
     & \times \left( \frac{2^{n(r_1+r_2)} \pi^{nr_2} }{|D_k|^{n/2} } C(k,n)+(r_1+r_2-1)!\,c(n,d)\, \zeta_k\left(\frac{nd-1}{d}\right)\right),
\end{aligned}
\end{equation}
with $c(n,d)$ being the constant from \eqref{N(I,2,X)} and $C(k,n)$ a constant depending only on $k$ and $n$ satisfying $\sum_{N(J) > M} \frac{1}{N(J)^n} \le C(k,n) M^{1-n}$ for all real $M\ge1$.
\end{theorem}
\begin{proof}[Proof of Theorem~\ref{lem:countgen_explicit}]
If $N(J) > \frac{X^d}{N(I)}$, then $N(IJ) = N(I)N(J) > X^d$. Since any nonzero element $\alpha \in IJ$ satisfies $H^d(\alpha)\ge |\mathrm{Norm}_{k/\mathbb{Q}}(\alpha)| \ge N(IJ) > X^d$, and since $H(\alpha_1,\dots,\alpha_n)\ge H(\alpha_i)$ for each $i$, no nonzero tuple $(\alpha_1,\dots,\alpha_n) \in (IJ)^n$ can satisfy $H(\alpha_1,\dots,\alpha_n) \le X$.

If $(\alpha_1,\dots,\alpha_n)\in I^n$ is not the zero tuple, then the ideal $(\alpha_1,\dots,\alpha_n)$ is nonzero and contained in $I$, so $(\alpha_1,\dots,\alpha_n) = IJ$ for a unique ideal $(0)\neq J \subseteq \mathcal{O}_k.$
This implies
$$\sum_{(0)\neq J \subseteq \mathcal{O}_k} N^*(IJ, n, X)=N(I,n,X).
$$
As shown above, $N(IJ,n,X)=0$, and hence also $N^*(IJ,n,X)=0$, whenever $N(J)>X^d/N(I)$. Therefore every sum over ideals in the following computation has only finitely many nonzero terms, and the sums may be rearranged freely.
Thus,
\begin{align*}
\sum_{{(0)\neq} J \subseteq \mathcal{O}_k} \mu_k(J) N(IJ,n, X)
&= \sum_{{(0)\neq} J \subseteq \mathcal{O}_k} \sum_{(0)\neq Q \subseteq \mathcal{O}_k} \mu_k(J) N^*(IJQ, n, X) \\
&= \sum_{{(0)\neq} A \subseteq \mathcal{O}_k} N^*(IA, n, X) \left( \sum_{J \mid A} \mu_k(J) \right) \\
&= N^*(I, n, X),
\end{align*}
since $\sum_{J\mid A}\mu_k(J)$ equals $1$ if $A=(1)$ and $0$ otherwise.
We have shown that
\begin{equation}\label{mobiuseq}
    N^*(I,n, X) = \sum_{(0)\neq J \subseteq \mathcal{O}_k} \mu_k(J) N(IJ,n, X).
\end{equation} Note that the sum in \eqref{mobiuseq} is again a finite sum:
\begin{equation}\label{countexact}
N^*(I, n, X) = \sum_{N(J) \le \frac{X^d}{N(I)}} \mu_k(J) N(IJ, n, X).
\end{equation}
From \eqref{N(I,2,X)}, applied to the ideal $IJ$ (note that $X\ge N(IJ)^{1/d}$ when $N(J)\le X^d/N(I)$), for each such $J$ we have
\begin{equation}\label{N(IJ,n,X)}
\begin{aligned}
&\left| N(IJ, n, X) - \frac{2^{nr_2} \mathrm{vol}(Z(X^d))}{|D_k|^{n/2} N(IJ)^n } \right|\\
&\qquad\le c(n,d) \left( \frac{X}{N(IJ)^{1/d}} \right)^{nd-1} (\log X)^{r_1+r_2-1}.
\end{aligned}
\end{equation}
Writing
\[
N(IJ, n, X) = \frac{2^{nr_2} \mathrm{vol}(Z(X^d))}{|D_k|^{n/2} N(I)^n N(J)^n} + E_{IJ},
\]
with $|E_{IJ}|$ bounded by the right-hand side of \eqref{N(IJ,n,X)}, and substituting this into \eqref{countexact}, we obtain
\begin{equation}\label{counterror}
\begin{aligned}
N^*(I, n, X) ={}& \frac{2^{nr_2} \mathrm{vol}(Z(X^d))}{|D_k|^{n/2} N(I)^n} \sum_{N(J) \le \frac{X^d}{N(I)}} \frac{\mu_k(J)}{N(J)^n}\\
&+ \sum_{N(J) \le \frac{X^d}{N(I)}} \mu_k(J) E_{IJ}.
\end{aligned}
\end{equation}
Applying the triangle inequality, $|\mu_k(J)| \le 1$ and $N(IJ)^{1/d}=N(I)^{1/d}N(J)^{1/d}$, we bound the error sum by
\begin{equation}\label{boundtailmobius}
\begin{aligned}
&\left| \sum_{N(J) \le \frac{X^d}{N(I)}} \mu_k(J) E_{IJ} \right|\\
&\qquad\le c(n,d) \left(\frac{X}{N(I)^{1/d}}\right)^{nd-1} (\log X)^{r_1+r_2-1} \sum_{N(J) \le \frac{X^d}{N(I)}} \frac{1}{N(J)^{\frac{nd-1}{d}}}.
\end{aligned}
\end{equation}
Since $\frac{nd-1}{d} > 1$ for $n \ge 2$ and $d \ge 2$, we can bound the partial sum by the  Dedekind zeta function:
\[
\sum_{N(J) \le \frac{X^d}{N(I)}} \frac{1}{N(J)^{\frac{nd-1}{d}}} \le \sum_{(0)\neq J \subseteq \mathcal{O}_k} \frac{1}{N(J)^{\frac{nd-1}{d}}} = \zeta_k\left( \frac{nd-1}{d} \right).
\]
As a result,
\begin{equation}\label{Eij}
\begin{aligned}
&\left| \sum_{N(J) \le \frac{X^d}{N(I)}} \mu_k(J) E_{IJ} \right|\\
&\qquad\le c(n,d) \left(\frac{X}{N(I)^{1/d}}\right)^{nd-1} (\log X)^{r_1+r_2-1}\, \zeta_k\Big(\frac{nd-1}{d}\Big).
\end{aligned}
\end{equation}
To deal with the main term, we write
\begin{equation}\label{completeseries}
    \sum_{N(J) \le \frac{X^d}{N(I)}} \frac{\mu_k(J)}{N(J)^n} = \frac{1}{\zeta_k(n)} - \sum_{N(J) > \frac{X^d}{N(I)}} \frac{\mu_k(J)}{N(J)^n}.
\end{equation}
It was shown in \cite{schanuel} that
\begin{equation}\label{dedekindbound}
    \left|\sum_{N(J) > M} \frac{\mu_k(J)}{N(J)^n}\right| \le \sum_{N(J) > M} \frac{1}{N(J)^n}\le C(k,n)M^{1-n}
\end{equation}
for $n>1$ and $M\ge 1$.  Taking $M=X^d/N(I)>1$, we see that the tail sum of \eqref{completeseries} is bounded  by
\begin{equation}\label{boundmobius}
    \left| \sum_{N(J) > \frac{X^d}{N(I)}} \frac{\mu_k(J)}{N(J)^n} \right| \le C(k,n) \left(\frac{X^d}{N(I)}\right)^{1-n}.
\end{equation}

Substituting \eqref{volZX} into \eqref{counterror}, we obtain
\begin{equation}\label{combinedcount}
\begin{aligned}
    N^*(I, n, X) ={} & \frac{2^{n(r_1+r_2)} \pi^{nr_2} X^{nd} P(\log X^{nd})}{|D_k|^{n/2} N(I)^n} \left(\frac{1}{\zeta_k(n)} - \sum_{N(J) > \frac{X^d}{N(I)}} \frac{\mu_k(J)}{N(J)^n}\right)\\
    &+\sum_{N(J) \le \frac{X^d}{N(I)}}\mu_k(J) E_{IJ}.
\end{aligned}
\end{equation}
Thus,
\begin{equation}\label{mainterm}
\begin{aligned}
    &\left| N^*(I, n, X) - \frac{2^{n(r_1+r_2)} \pi^{nr_2} X^{nd} P(\log X^{nd})}{|D_k|^{n/2} N(I)^n{\zeta_k(n)}} \right|\\
    &\quad\leq \frac{2^{n(r_1+r_2)} \pi^{nr_2} X^{nd} P(\log X^{nd})}{|D_k|^{n/2} N(I)^n}\left| \sum_{N(J) > \frac{X^d}{N(I)}} \frac{\mu_k(J)}{N(J)^n}\right|\\
    &\qquad+\left|\sum_{N(J) \le \frac{X^d}{N(I)}}\mu_k(J) E_{IJ}\right|.
\end{aligned}
\end{equation}
Combining both error estimates in \eqref{Eij} and \eqref{boundmobius}, and using $X^{nd}N(I)^{-n}\big(X^d/N(I)\big)^{1-n}=X^d/N(I)$, we get that the right side of \eqref{mainterm} can be majorized by
\begin{equation}\label{twoerrors}
\begin{aligned}
     & \frac{2^{n(r_1+r_2)} \pi^{nr_2} X^d P(\log X^{nd})}{|D_k|^{n/2} N(I)} C(k,n)\\
      & +c(n,d)\, \zeta_k\left(\frac{nd-1}{d}\right) \left(\frac{X}{N(I)^{1/d}}\right)^{nd-1} (\log X)^{r_1+r_2-1}.
     \end{aligned}
\end{equation}
Finally, since $P(x)$ is a polynomial with positive coefficients of degree $r_1+r_2-1$ with leading coefficient $\dfrac{1}{(r_1+r_2-1)!}$, and since $\log X^{nd}\ge\log X>0$, we get
\begin{equation}\label{bound logX}
    (\log X)^{r_1+r_2-1}\leq (r_1+r_2-1)!\, P(\log X)\leq (r_1+r_2-1)!\, P(\log X^{nd}).
\end{equation}
Combining \eqref{bound logX} with the fact that $\frac{X^d}{N(I)}\le\left(\frac{X}{N(I)^{1/d}}\right)^{nd-1}$ (which holds since $X>N(I)^{1/d}$ and $nd-1\ge d$), we can majorize \eqref{twoerrors} by
\begin{align*}
    &\left(\frac{X}{N(I)^{1/d}}\right)^{nd-1}P(\log X^{nd})\\
    &\times \left(\frac{2^{n(r_1+r_2)} \pi^{nr_2} }{|D_k|^{n/2} } C(k,n)+(r_1+r_2-1)!\,c(n,d)\, \zeta_k\left(\frac{nd-1}{d}\right)\right)=E(I,n,X).
\end{align*}
This proves the theorem.
\end{proof}
\section*{Acknowledgements}
I am indebted to my Ph.D. advisor, Shabnam Akhtari, for her careful reading of an earlier version of this manuscript and for motivating me to work on the problems considered here. 

\end{document}